\documentclass[10 pt]{amsart}

\usepackage{graphicx}
\usepackage{tikz}
\usepackage{tikz-cd}
\usepackage{float}
\usepackage{tabularx}
\usepackage{mathtools}
\usepackage{amsbsy}
\usepackage{amsmath}
\usepackage{amssymb}
\usepackage[utf8]{inputenc}
\usepackage{graphicx}%
\usepackage{multirow}%
\usepackage{amsmath,amssymb,amsfonts}%
\usepackage{amsthm}
\usepackage{mathrsfs}%
\usepackage[title]{appendix}%
\usepackage{xcolor}%
\usepackage{textcomp}%
\usepackage{manyfoot}%
\usepackage{booktabs}%
\usepackage{listings}
\usepackage{amssymb}
\usepackage{amsfonts}
\usepackage{amsmath}
\usepackage{epsfig}
\usepackage{indentfirst}
\usepackage[usenames,dvipsnames]{pstricks}
\usepackage{pst-grad}
\usepackage{pst-plot}
\usepackage[margin=1.0in]{geometry}
\usepackage{graphicx}
\usepackage{tikz}
\usepackage{tikz-cd}
\usepackage{float}
\usepackage{tabularx}
\usepackage{mathtools}
\usepackage{todonotes}
\usepackage{lineno}
\usepackage{bbm}
\usepackage[colorlinks]{hyperref}
\usepackage{graphicx}
\newsavebox{\SWDupdatedbox}
 \newtheorem{theorem}{Theorem}[subsection]
 \newtheorem{corollary}[theorem]{Corollary}
 \newtheorem{lemma}[theorem]{Lemma}
 \newtheorem{proposition}[theorem]{Proposition}
  
 \theoremstyle{definition}
 
 \theoremstyle{remark}

 \numberwithin{equation}{section}

\DeclareMathOperator {\Hom}{Hom}
\DeclareMathOperator {\End}{End}

\DeclareMathOperator {\Gl}{GL}
\DeclareMathOperator {\Or}{O}
\DeclareMathOperator {\Sp}{Sp}
\DeclareMathOperator {\arrow}{arrow}

\newcommand{\s}[1]{{\color{red} \sf S: [#1]}}

\newcommand{\A}{\mathcal{A}}
\newcommand{\B}{\mathcal{B}}

\newcommand{\Sg}{\mathfrak{S}}

\newcommand{\bdel}{\pmb{\delta}}
\newcommand{\epsi}{\pmb{\epsilon}}

\newcommand{\ch}{\mathrm{char}}
\newcommand{\Sym}{\mathrm{Sym}}
\newcommand{\Id}{\mathrm{Id}}

\newcommand{\BrauerPair}[3]{%
\begin{tikzpicture}[x=1cm,y=1cm,every node/.style={font=\small,inner sep=3pt},
 inc/.style={-{Stealth[length=4pt]},thin,shorten >=1pt,shorten <=1pt},
 focus/.style={draw=black!70,rounded corners=2pt,inner sep=4pt}]
\path[use as bounding box] (-2.72,-3.88) rectangle (12.92,1);
\foreach \x/\t in {0/Groups,5.1/Tensor space,10.2/Diagram algebras}
  \node[font=\small\scshape] at (\x,.68) {\t};
\node (a) at (0,0) {$\mathrm{GL}(U)$};
\node (b) at (0,-1.05) {$\mathrm{GL}(\mathrm{Sym}^2 V)\times\mathrm{GL}(\Lambda^2 V)$};
\node (c) at (-1.75,-2.30) {$\Delta\mathrm{GL}(V)$};
\node[focus] (d) at (1.75,-2.30) {$?$};
\node (e) at (0,-3.55) {$\Delta #1$};
\node at (5.1,-.62) {$U=V\otimes V$};
\node[font=\large] at (5.1,-1.57) {$\scalebox{2}[1.4]{$\curvearrowright$} \quad U^{\otimes r} \quad \scalebox{2}[1.4]{$\curvearrowleft$}$};
\node at (5.1,-2.39) {$\dim V=#3$};
\node (A) at (10.2,0) {$k\mathfrak S_r$};
\node (B) at (10.2,-1.05) {$kW_r$};
\node (C) at (8.45,-2.30) {$k\mathfrak S_{2r}$};
\node[focus] (D) at (11.95,-2.30) {$\mathcal B(C_r,#2)$};
\node (E) at (10.2,-3.55) {$\mathcal B_{2r}(#2)$};
\foreach \s/\t in {b/a,c/b,d/b,e/c,e/d,A/B,B/C,B/D,C/E,D/E}
  \draw[inc] (\s)--(\t);
\end{tikzpicture}}

\begin{document}

\renewcommand{\baselinestretch}{1.1}
\title[Schur-Weyl duality for Brauer algebras of type $C$]{Schur-Weyl duality for Brauer algebras of type $C$}
\author{Sulakhana Chowdhury}\address{Department of Mathematics, Indian Institute of Technology Bombay,
Powai, Mumbai, 400 076, India, \newline
Email: sulakhana@math.iitb.ac.in, sulakhanachowdhury8@gmail.com}
\author{Shripad M. Garge}\address{ Department of Mathematics, Indian Institute of Technology Bombay,
Powai, Mumbai, 400 076, India, \newline
Email: shripad@math.iitb.ac.in, smgarge@gmail.com}



\begin{abstract}
The Brauer algebra of type $C$, denoted by $\mathcal{B}(C_r, n)$, can be realized as the subalgebra of the Brauer algebra of type $A_{2r-1}$ spanned by all Brauer diagrams that are symmetric with respect to their central vertical axis. 
Let $V$ be an $n$-dimensional vector space over an algebraically closed field $k$ of characteristic zero, equipped with a nondegenerate symmetric bilinear form. 
In this paper, we describe an action of $\mathcal{B}(C_r,n)$ on $V^{\otimes 2r} \cong (V \otimes V)^{\otimes r}$ commuting with the diagonal action of the group $\mathfrak{G}\cong C_2 \times \mathrm{O}_{\frac{n(n+1)}{2}-1}(k) \times \mathrm{O}_{\frac{n(n-1)}{2}}(k)$ on $V^{\otimes 2r}$, where $C_2$ is the cyclic group of order $2$. 
We show that the images of $k \mathfrak{G}$ and $\mathcal{B}(C_r,n)$ are mutual centralizers in $\mathrm{End}_k(V^{\otimes 2r})$, proving a Schur--Weyl duality.  More generally, the images of $\B(C_r, n)$ coincide with the centralizer of the action of $\mathfrak{G}$ over any algebraically closed field of characteristic other than $2$ in which $n$ is an invertible element.
We also determine precisely when this action is faithful. 
Moreover, starting with a $2n$-dimensional symplectic space $V$, we prove analogous bicentralizer and faithfulness results for $\B(C_r, -2n)$.   
\end{abstract}

\maketitle

\setcounter{tocdepth}{1}

\tableofcontents

\section{Introduction} \label{SEC: Introduction}

Schur-Weyl duality is one of the cornerstones of representation theory, connecting representations of infinite groups with the representations of finite-dimensional algebras.  
Let $V$ be an $n$-dimensional vector space over an algebraically closed field of characteristic zero.
The classical Schur-Weyl duality \cite{Schur1927} states that the diagonal action of $\Gl(V)$ and the place-permutation action of the symmetric group $\Sg_r$ on a tensor space $V^{\otimes r}$, $r \in \mathbb{N}$, satisfy the bi-centralizer property: the images of the induced algebra actions are mutual centralizers. 
More generally, the term {\emph{Schur-Weyl duality}} describes such a relationship between two commuting algebra actions. 
A common approach to obtaining further Schur-Weyl dualities is to restrict the group action and determine the resulting larger centralizer algebra. 

Using invariant theory, Brauer \cite{Br37} identified the centralizer of the action of the orthogonal group on $V^{\otimes r}$, where $\dim V=n$, with the image of the Brauer algebra $\B_{r}(n)$. 
For a $2n$-dimensional vector space $V$, the centralizer of the symplectic group $\Sp(V)$ on $V^{\otimes r}$ is similarly the image of the Brauer algebra $\B_r(-2n)$ \cite{Br37}. 

In these familiar Schur–Weyl constructions, one begins with a given group action and determines its centralizer algebra.
This raises a natural question.
Given an action of a subalgebra of the Brauer algebra on tensor space, can one construct a group whose action satisfies the bicentralizer property with the given algebra action? 
In this paper, we address this question for a particular subalgebra of the classical Brauer algebra, namely the Brauer algebra of type $C$. 
To the best of our knowledge, proving the Schur-Weyl duality by constructing the corresponding group from the given diagram-algebra action is new.

Cohen, Frenk, and Wales (\cite{CFW09}) associated a Brauer algebra with each Coxeter group of various types and studied the resulting algebras for simply laced Dynkin diagrams of types $A, D, E$. 
For the Dynkin diagram of type $A_{2r-1}$, their construction recovers the classical Brauer algebra $\B_{2r}(\delta)$. 
Subsequently, Cohen, Liu and Yu (\cite{CLY}) introduced the Brauer algebra of type $C_r$, denoted by $\B(C_r, \delta)$, and realized it as the subalgebra of $\B_{2r}(\delta)$ spanned by Brauer diagrams which are symmetric about their central vertical axis (see Section \ref{SEC:Brauer algebras of type C}). 
More recently, Chowdhury and Thangavelu \cite{CGtypeC} studied the modular representation theory, and Dimpi, Chowdhury, and Thangavelu \cite{DCG} determined a sufficient condition for being semisimple. 
In this paper, we define an action of $\B(C_r,n)$ on $V^{\otimes 2r}$, for $\dim(V) = n$, construct a group \(\mathfrak G\) and establish Schur–Weyl duality between their actions. 

Using the embedding in \cite{CLY}, we restrict the action of the classical Brauer algebra on $V^{\otimes 2r}$ to the Brauer algebra of type $C_r$. 
Set $U=V \otimes V$. 
We identify $V^{\otimes 2r} \cong (V \otimes V)^{\otimes r} \cong U^{\otimes r} $ (see Lemma \ref{2r fold tensor space V iso to r fold tensor space U}). 
We then determine a subgroup of $\Gl(U)$ whose diagonal action on $U^{\otimes r}$ satisfies the bicentralizer property with the given action of the algebra.

In this context, it is natural to consider the group algebra of the hyperoctahedral group $W_r$, which is a subalgebra of both $k\Sg_{2r}$ and $\B(C_r, \delta)$. 
Under the above identification, the action of $W_r$ on $U^{\otimes r}$ is generated by place permutation and the flip maps on each $U$. 
The centralizer of the action is the image of the group algebra of $\Gl(\Sym^2V) \times \Gl(\Lambda^2V)$. 
This gives a new realization of Schur-Weyl duality for $W_r$ in the context of Brauer algebras of type $C$. 
We shall study this duality in detail in a forthcoming paper. 
The two figures below summarize the relationships between these Schur-Weyl dualities in the orthogonal and symplectic group cases, respectively.

For a group $G \hookrightarrow \Gl(Z)$, $\Delta G$ denotes $\{g \otimes g \in \Gl(Z \otimes Z)\}$. 
Note that \(U\) denotes \(V\otimes V\) below.
Further, arrows in the figures indicate inclusions and corresponding positions give Schur--Weyl pairs.

\begin{figure}[!ht]
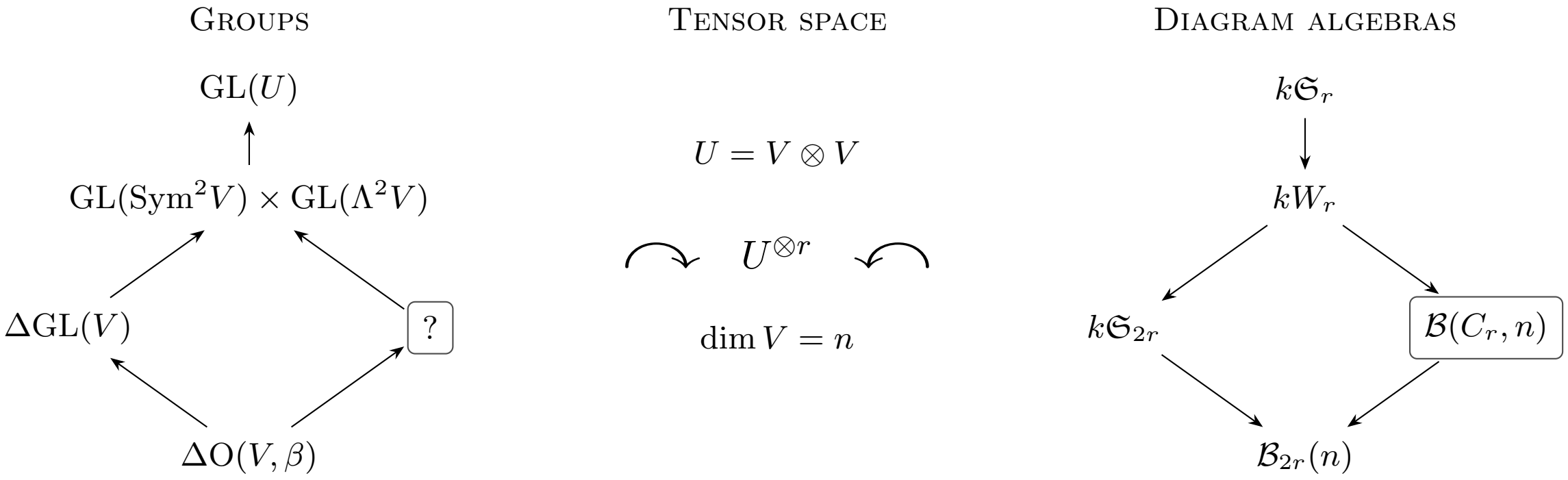

\centering
\BrauerPair{\mathrm O(V,\beta)}{n}{n}
\caption{Schur--Weyl dualities in the orthogonal case.}
\label{fig:orthogonal-actions}
\end{figure}
\begin{figure}[!ht]
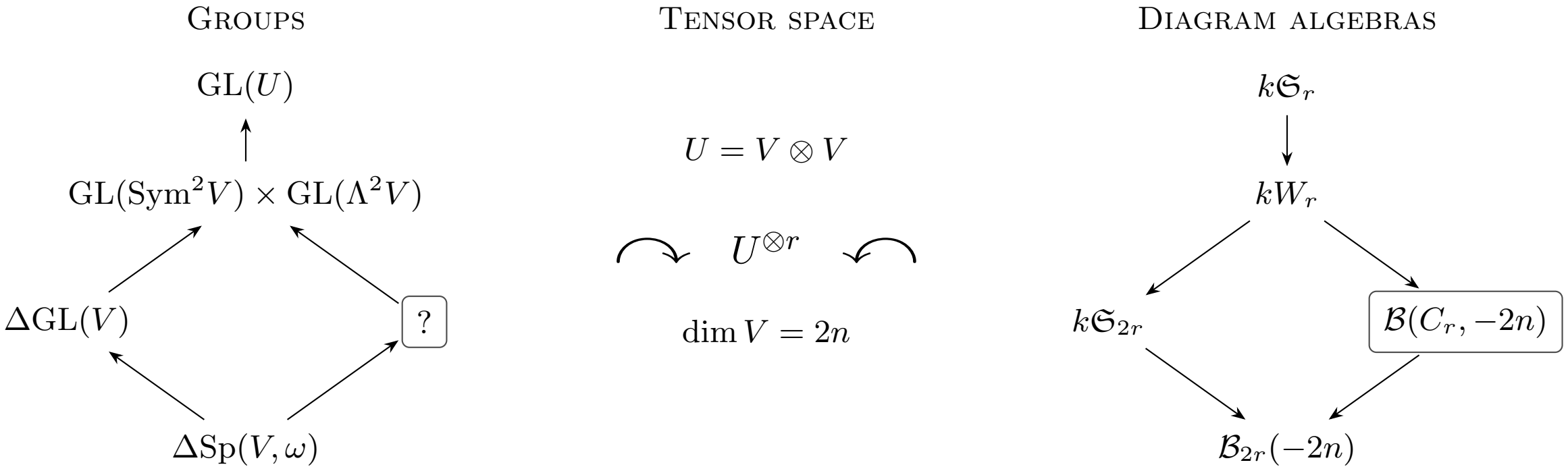

\centering
\BrauerPair{\mathrm{Sp}(V,\omega)}{-2n}{2n}
\caption{Schur--Weyl dualities in the symplectic case.}
\label{fig:symplectic-actions}
\end{figure}

\vskip3mm
The induced product form $\beta_U=\beta \times \beta$ makes $U$ an orthogonal space. 
The flip map $\tau$ and the contraction-insertion map $c$ decompose $U$ orthogonally into the scalar, traceless symmetric, and alternating tensor spaces. 
This decomposition motivates us to define $\mathfrak{G}$ as the subgroup of $\Or(U, \beta_U)$ consisting of elements commuting with both $\tau$ and $c$. 
In Proposition \ref{G is iso to direct product of} and Corollary \ref{G is isomorphic to C2 times O times O}, we identify this group as 
\[
\mathfrak{G} \cong C_2 \times \Or_{\frac{n(n+1)}{2}-1}(k) \times \Or_{\frac{n(n-1)}{2}}(k),
\]
where $C_2$ is the cyclic group of order two. 

Our main results are Theorem \ref{Im of Brau of type C is central of G} and Theorem \ref{Im of G is central of type C}, which show that the diagonal action of $\mathfrak{G}$ on $W = U^{\otimes r}$ and the right action of $\B(C_r, n)$ satisfy the bicentralizer property:
\[
\Psi_W (\B(C_r,n)^{\mathrm{op}})= \End_{k \mathfrak{G}}(W), \qquad \text{and } \qquad \Phi_W(k \mathfrak{G})= \End_{\B(C_r, n)}(W) .
\]
Here $\Phi_W$ is the induced group algebra representation, and $\Psi_W$ is the homomorphism from the opposite algebra associated with the right action. 

The proof of Theorem \ref{Im of Brau of type C is central of G} remains valid over any algebraically closed field \(k\) of characteristic different from \(2\), provided that \(n\) is invertible in \(k\). Indeed, these assumptions ensure that the orthogonal decomposition of \(U\) and the projections constructed in Proposition \ref{Orgonal decomposition of U} are well defined. Moreover, the description of the equivariant Hom-spaces in Proposition \ref{Using Lehrer and Zhang paper} follows in positive characteristic from the orthogonal Schur–Weyl duality of \cite[Theorem 1.2(b)]{DH09}. The remaining arguments are independent of the characteristic of \(k\).

Theorem \ref{injectivity for orthogonal case} further shows that this algebra is faithful when $r \leq \frac{n(n-1)}{2}$. 
Thus, under this condition, 
\[
\B(C_r, n)^{\mathrm{op}} \cong \End_{k \mathfrak{G}}(W).
\]
The key step in the proof is to show that the projections onto the tensor summands arising from the decomposition of $U$ belong to the image of $\B(C_r,n)$. 
These projections reduce this problem to equivariant $\Hom$-spaces for the three orthogonal factors of $\mathfrak{G}$. 
By using the first fundamental theorem for orthogonal groups (\cite[Theorem 3.1]{LZ12}), we express these spaces in terms of pairing maps, and we show in Lemma \ref{Brauer algebra action} that all these maps are linear combinations of the projections with the ordinary Brauer action on $U^{\otimes r} $, whose image lies in the images of $\B(C_r,n)$. 
Since $\mathfrak{G}$ is reductive, we prove the second equality from the double centralizer theorem. 
We also prove injectivity of $\Psi_W$ under some condition such that $\B(C_r,n)^{\mathrm{op}}$ is isomorphic to its centralizer. 

Finally, we also study the corresponding construction for the symplectic Brauer action. 
In this setting, $V$, of dimension $2n$, is equipped with a nondegenerate alternating bilinear form $\beta$, but the induced form $\beta_U= \beta \times \beta$ on $U$ is again symmetric. 
The scalar summand now lies in the alternating tensor space, and the resulting group is 
\[
\mathfrak{G}_{\mathrm{sp}}\cong C_2 \times \Or_{n(2n+1)}(k) \times \Or_{n(2n-1)-1}(k) .
\]
We prove in Theorem \ref{sym case bicentralizer theorem}, Schur-Weyl duality between $\mathfrak{G}_{\mathrm{sp}}$ and $\B(C_r, -2n)$.
As in the orthogonal case, the image of $\B(C_r, -2n)$ coincides with the centralizer of the action of $\mathfrak{G}_{\mathrm{sp}}$ over any algebraically closed field of characteristic $k \neq 2$, and $n$ is invertible in $k$. 
We further determine the faithfulness condition in Theorem \ref{sym case when the map is faithful}.

The paper is organized as follows: 
The next section, Section \ref{SEC: Preliminaries}, recalls classical Schur-Weyl duality and its orthogonal and symplectic analogues. 
Then Section \ref{SEC:Brauer algebras of type C} reviews the structure of Brauer algebras of type $C$ and constructs their action on the tensor spaces. 
The fourth section establishes the decomposition of $U$, identifies $\mathfrak{G}$, and proves that the two actions commute. 
We prove the bicentralizer property and determine the faithfulness condition in Section \ref{SEC: Double centralizer property}. 
Finally, Section \ref{SEC: The symplectic case} develops the corresponding duality if we consider the symplectic action of $\B(C_r,-2n)$ on tensor spaces.

\section{The Schur-Weyl duality} \label{SEC: Preliminaries}
In this section, we review the classical form of Schur–Weyl duality. Let $n,r\in \mathbb{N}$, and let $k$ be an algebraically closed field of characteristic zero unless otherwise mentioned. Let $V$ be an $n$-dimensional vector space over $k$. Throughout this paper, endomorphisms are multiplied by composition. Consequently, a right action of an algebra $A$ on a vector space $M$ induces a $k$-algebra homomorphism 
\[
A^{\mathrm{op}} \longrightarrow \End_k(M), \qquad a \longmapsto (m \mapsto m \cdot a).
\]
The general linear group $\Gl(V)$ acts diagonally on the $r$-fold tensor space $V^{\otimes r}$ on the left, while the symmetric group $\Sg_r$ acts by place permutations on the right. These two actions commute and induce $k$-algebra homomorphisms  
\[
\varphi: k\Gl(V) \longrightarrow \End_{k}(V^{\otimes r}) \qquad \text{and} \qquad  \End_{k}(V^{\otimes r}) \longleftarrow (k\Sg_r)^{\mathrm{op}}: \psi.
\]
The classical Schur-Weyl duality describes the resulting bicentralizer relationship between these two actions:
\begin{enumerate}
    \item $\varphi\big(k\Gl(V)\big)= \End_{k\Sg_r}(V^{\otimes r})$ and $\psi((k\Sg_r)^{\mathrm{op}})= \End_{k\Gl(V)}(V^{\otimes r})$.
    \item If $n\geq r$, then $\psi$ is injective, and $(k\Sg_r)^{\mathrm{op}} \cong \End_{k\Gl(V)}(V^{\otimes r})$.
    \item Moreover, since $\ch~k=0$, there is a multiplicity-free decomposition of $V^{\otimes r}$ as a $k\Gl(V)- k\Sg_r$-bimodule:
    \[
    V^{\otimes r} \cong  \bigoplus_{\lambda} V(\lambda) \otimes S^{\lambda},
    \]
    where $\lambda$ varies over the set of all partitions of $r$ with at most $n$ parts. Here, $V(\lambda)$ is the irreducible polynomial $\Gl(V)$-module of highest weight $\lambda$, and $S^{\lambda}$ is the Specht module indexed by $\lambda$. 
\end{enumerate}

\subsection{Orthogonal Schur-Weyl duality}\label{Orthogonal Schur-Weyl duality}
The orthogonal analogue of the classical Schur-Weyl duality is given by Brauer \cite{Br37}. Suppose that $V$ is an $n$-dimensional vector space over $k$, equipped with a nondegenerate symmetric bilinear form $\beta:V\times V \longrightarrow k$. Let $\Or(V)$ denote the corresponding orthogonal group. When the action of $\Gl(V)$ is restricted to $\Or(V)$, the right action of $\Sg_r$ on $V^{\otimes r}$ extends to a right action of the Brauer algebra $\B_r(n)$. The algebra $\B_r(n)$ is generated by $\{ E_i, R_i: i=1, \ldots r-1\}$. Let $\{ v_1, \ldots, v_n\}$ be an orthonormal basis of $V$, and define $\Omega_V= \sum_{k=1}^n v_k \otimes v_k\in V \otimes V$. For $1 \leq j \leq r-1$, the right action $\B_r(n)$ on $V^{\otimes r}$ is given by 
\begin{align*}\label{Brauer algebras action}
    (v_{i_1} \otimes \cdots \otimes v_{i_r})\cdot R_j &= (v_{i_1} \otimes \cdots v_{i_{j-1}} \otimes (v_{i_{j+1}} \otimes v_{i_j} ) \otimes v_{i_{j+2}} \otimes \cdots \otimes v_{i_r}),\\
    (v_{i_1} \otimes \cdots \otimes v_{i_r})\cdot E_j &=\beta(v_{i_j}, v_{i_{j+1}})   (v_{i_1} \otimes \cdots v_{i_{j-1}} \otimes \Omega_V\otimes v_{i_{j+2}} \otimes \cdots \otimes v_{i_r}).
\end{align*}
These actions induce $k$-algebra homomorphisms
\[
\varphi:k\Or(V)\longrightarrow \End_k(V^{\otimes r}) \qquad \text{ and } \qquad \End_k(V^{\otimes r})\longleftarrow \B_r(n)^{\mathrm{op}}:\rho,
\]
where $\varphi$ denotes the restriction of action of $\Gl(V)$ on $V^{\otimes r}$. These two actions commute with each other. The orthogonal Schur--Weyl duality gives the following.
\begin{enumerate}
    \item[(1)] The images are mutual centralizers:
    \[
    \varphi\bigl(k\Or(V)\bigr) =\End_{\B_r(n)}(V^{\otimes r})
    \qquad\text{and}\qquad \rho\bigl(\B_r(n)^{\mathrm{op}}\bigr) =\End_{k\Or(V)}(V^{\otimes r}).
    \]
    \item[(2)] If $n\geq r$, then $\rho$ is injective. Consequently, $ (\B_r(n))^{\mathrm{op}}\cong\End_{k\Or(V)}(V^{\otimes r}).$
    \item[(3)] Since $\ch k=0$, there is a multiplicity-free decomposition of
    $V^{\otimes r}$ as a $k\Or(V)$--$\B_r(n)$-bimodule:
    \[
    V^{\otimes r} \cong \bigoplus_{f=0}^{\lfloor r/2\rfloor}
    \ \bigoplus_{\substack{\lambda\vdash r-2f\\
                    \ell( \lambda) \leq n}} V(\lambda) \otimes C^{\lambda'}.
    \]
    Here, $\lambda'=(\lambda_1', \lambda_2', \ldots)$ denotes the conjugate partition of $\lambda$,
    $V(\lambda)$ is the irreducible $\Or(V)$-module indexed
    by $\lambda$, and $C^{\lambda'}$ is the corresponding irreducible $\B_r(n)$-module occurring in $V^{\otimes r}$. 
\end{enumerate}

\subsection{Sympletic Schur-Weyl duality}\label{Sympletic Schur-Weyl duality}
Let $V$ be a $2n$-dimensional vector space over $k$, equipped with a nondegenerate alternating bilinear form $\beta$. Choose a sympletic basis $\{v_1, \ldots, v_{2n}\}$ satisfying 
\[
\beta(v_a, v_b)= \beta(v_{n+a}, v_{n+b})=0, \quad \beta(v_a, v_{n+b})= \delta_{a,b}, \qquad 1 \leq a,b \leq n. 
\]
Set $\Pi_V:= \sum\limits_{a=1}^n (v_{n+a} \otimes v_a -v_a \otimes v_{n+a})$. The classical Brauer algebra $\B_r(-2n)$ acts on $V^{\otimes r}$ on the right by 
\begin{align*}\label{Brauer algebras sympletic action}
    (v_{i_1} \otimes \cdots \otimes v_{i_r})\cdot R_j &= -(v_{i_1} \otimes \cdots v_{i_{j-1}} \otimes (v_{i_{j+1}} \otimes v_{i_j} ) \otimes v_{i_{j+2}} \otimes \cdots \otimes v_{i_r}),\\
    (v_{i_1} \otimes \cdots \otimes v_{i_r})\cdot E_j &=\beta(v_{i_j}, v_{i_{j+1}})   (v_{i_1} \otimes \cdots v_{i_{j-1}} \otimes \Pi_{V} \otimes v_{i_{j+2}} \otimes \cdots \otimes v_{i_r}).
\end{align*}
Let $\Sp(V)$ be the symplectic group with respect to the bilinear form $\beta$. The diagonal left action of $\Sp(V)$ commutes with this action. Denote the induced algebra homomorphisms by 
\[
\varphi:k\Sp(V)\longrightarrow \End_k(V^{\otimes r}) \qquad \text{ and } \qquad \End_k(V^{\otimes r})\longleftarrow \B_r(-2n)^{\mathrm{op}}:\tilde{\rho},
\]
where $\varphi$ denotes the restriction of action of $\Gl(V)$ on $V^{\otimes r}$. The symplectic Schur--Weyl duality gives the following.
\begin{enumerate}
    \item[(1)] The images are mutual centralizers:
    \[
    \varphi\bigl(k\Sp(V)\bigr) =\End_{\B_r(-2n)}(V^{\otimes r})
    \qquad\text{and}\qquad \tilde{\rho}\bigl(\B_r(-2n)^{\mathrm{op}}\bigr) =\End_{k\Sp(V)}(V^{\otimes r}).
    \]
    \item[(2)] If $n\geq r$, then $\tilde{\rho}$ is injective. Consequently, $ (\B_r(-2n))^{\mathrm{op}}\cong\End_{k\Sp(V)}(V^{\otimes r}).$
    \item[(3)] Since $\ch k=0$, there is a multiplicity-free decomposition of
    $V^{\otimes r}$ as a $k\Sp(V)$--$(\B_r(-2n))^{\mathrm{op}}$-bimodule:
    \[
    V^{\otimes r} \cong \bigoplus_{f=0}^{\lfloor r/2\rfloor}
    \ \bigoplus_{\substack{\lambda\vdash r-2f\\
                    \ell(\lambda)\leq n}} \Delta(\lambda) \otimes D^{\lambda'}.
    \]
    Here, $\lambda'=(\lambda_1', \lambda_2', \ldots)$ denotes the conjugate partition of $\lambda$,
    $\Delta(\lambda)$ is the irreducible $\Sp(V)$-module indexed
    by $\lambda$, and $D^{\lambda'}$ is the corresponding irreducible $\B_r(-2n)$-module corresponding to $\lambda'$ occurring in $V^{\otimes r}$. 
\end{enumerate}

In this paper, we replace the classical Brauer algebra by the Brauer algebra of type $C$ linearly spanned by all Brauer diagrams that are symmetric with respect to their central vertical axis. Our aim is to identify a group $\mathfrak{G}$ whose action on the corresponding tensor space satisfies a Schur-Weyl type bicentralizer property with the action of the Brauer algebra of type $C$. 

\section{Brauer algebras of type $C$}\label{SEC:Brauer algebras of type C}
In this section, we first recall the construction of $\B(C_r, \delta)$ and its embedding into the ordinary Brauer algebra. Specializing to $\delta=n$, we use the embedding to obtain a right action of $\B(C_r,n)$ on $U^{\otimes r}$ where $U=V \otimes V$. 

The Coxeter group of type $C_r$ can be viewed as the subgroup of the Coxeter group of type $A_{2r-1}$ fixed by the Dynkin diagram automorphism. Using this symmetry, Cohen, Liu, and Yu studied the Brauer algebra of type $C_r$ as the subalgebra of the classical Brauer algebra $\B_{2r}(\delta)$ on $2r$ strands (Brauer algebras of type $A_{2r-1}$) spanned by symmetric Brauer diagrams [\cite{CLY}, Theorem 1.1].

Let $\delta$ be an invertible element of $k$. Consider the diagram automorphism of $A_{2r-1}$ given by
\[
\sigma(j)= 2r-j, \quad 1 \leq j \leq 2r-1 \quad \text{for } 1 \leq j \leq 2r-1.
\]
This induces an involutive $k$-algebra automorphism, again denoted by $\sigma$, of the classical Brauer algebra $\B_{2r}(\delta)$. On its standard generators, 
\[
\sigma(R_j)= R_{2r-j},\quad \sigma(E_j)=E_{2r-j}.
\]
Diagrammatically, $\sigma$ corresponds to reflection about its central vertical axis. Thus, a Brauer diagram $D$ satisfies $\sigma(D)=D$ if and only if it is symmetric with respect to this axis. 

A Brauer diagram of type $C_r$ consists of two rows of $2r$ vertices, with each vertex joined to exactly one other vertex, such that the diagram is invariant under reflection about the central vertical axis. We label the vertices in each row, from left to right, by $1, \ldots, r,\overline{r}, \ldots, \overline{1} $, where $i$ and $\overline{i} $ are mirror images of one another. Equivalently, if the positions are numbered from $1$ to $2r$, then $\overline{i}=2r+1-i$. Thus, the vertical axis of symmetry passes between the vertices labeled $r$ and $\overline{r}$.

The Brauer algebra of type $C$, denoted by $\B(C_r, \delta)$, is the associative unital $k$-algebra spanned by all Brauer diagrams of type $C_r$. Multiplication is defined by diagram concatenation, with each closed loop removed and replaced by a factor of $\delta$. Thus a product having $l$ closed loops contributes the scalar $\delta^l$. The algebra $\B(C_r, \delta)$ is generated by
\[
\{s_j:j=0,1, \ldots, r-1\}\quad \text{ and } \quad \{e_j:j=0,1,\ldots,r-1\},
\]
as shown in Figure \ref{Generators of Brauer diagram of type C}. The defining relations among these generators are given in [\cite{CLY}, Definition 2.1]. 
\begin{center}
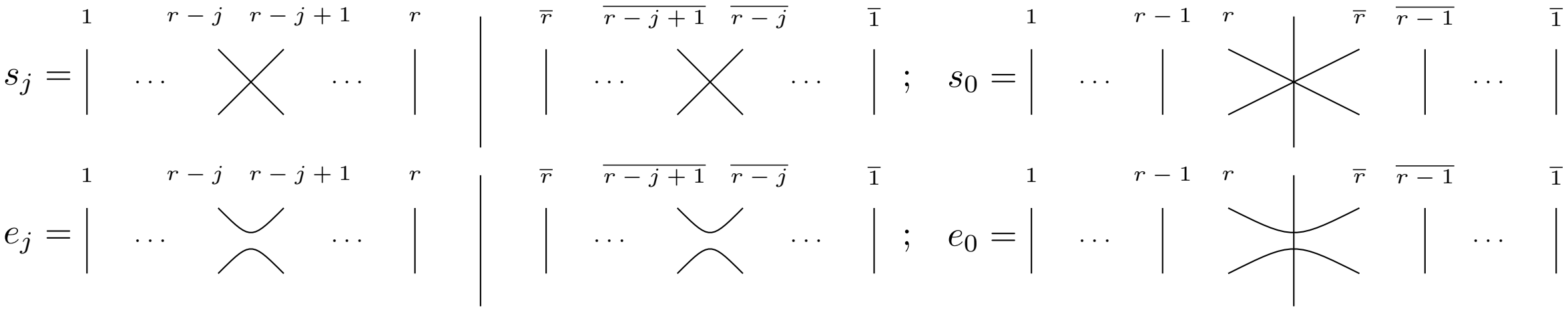
\begin{figure}[H]
\begin{tikzpicture}[x=0.65cm,y=0.65cm]
\draw[-] (0,0)-- (0,-1);
\draw[-] (2,0)-- (3,-1);
\draw[-] (3,0)-- (2,-1);
\draw[-] (5,0)-- (5,-1);
\draw[-] (6,0.5)-- (6,-1.5);
\draw[-] (7,0)-- (7,-1);
\draw[-] (9,0)-- (10,-1);
\draw[-] (10,0)-- (9,-1);
\draw[-] (12,0)-- (12,-1);
\node at (-0.75,-0.5) {$s_j=$};
\node at (0,0.5) {\tiny $1$};
\node at (1,-0.5) {\tiny $\cdots$};
\node at (1.65,0.5) {\tiny $r-j$};
\node at (3.25,0.5) {\tiny $r-j+1$};
\node at (4,-0.5) {\tiny $\cdots$};
\node at (5,0.5) {\tiny $r$};
\node at (7,0.5) {\tiny $\overline{r}$};
\node at (8,-0.5) {\tiny $\cdots$};
\node at (8.65,0.5) {\tiny $\overline{r-j+1}$};
\node at (10.25,0.5) {\tiny $\overline{r-j}$};
\node at (11,-0.5) {\tiny $\cdots$};
\node at (12,0.5) {\tiny $\overline{1}$};
\node at (12.5,-0.5) {;};
\end{tikzpicture}
\begin{tikzpicture}[x=0.65cm,y=0.65cm]
\draw[-] (0,0)-- (0,-1);
\draw[-] (2,0)-- (2,-1);
\draw[-] (3,0)-- (5,-1);
\draw[-] (4,0.5)-- (4,-1.5);
\draw[-] (5,0)-- (3,-1);
\draw[-] (6,0)-- (6,-1);
\draw[-] (8,0)-- (8,-1);
\node at (-0.75,-0.5) {$s_0=$};
\node at (0,0.5) {\tiny $1$};
\node at (1,-0.5) {\tiny $\cdots$};
\node at (2,0.5) {\tiny $r-1$};
\node at (3,0.5) {\tiny $r$};
\node at (5,0.5) {\tiny $\overline{r}$};
\node at (6,0.5) {\tiny $\overline{r-1}$};
\node at (7,-0.5) {\tiny $\cdots$};
\node at (8,0.5) {\tiny $\overline{1}$};
\end{tikzpicture}
\begin{tikzpicture}[x=0.65cm,y=0.65cm]
\draw[-] (0,0)-- (0,-1);
\draw[-] (2,0).. controls(2.5,-0.5).. (3,0);
\draw[-] (2,-1).. controls(2.5,-0.5).. (3,-1);
\draw[-] (5,0)-- (5,-1);
\draw[-] (6,0.5)-- (6,-1.5);
\draw[-] (7,0)-- (7,-1);
\draw[-] (9,0).. controls(9.5,-0.5).. (10,0);
\draw[-] (9,-1).. controls(9.5,-0.5).. (10,-1);
\draw[-] (12,0)-- (12,-1);
\node at (-0.75,-0.5) {$e_j=$};
\node at (0,0.5) {\tiny $1$};
\node at (1,-0.5) {\tiny $\cdots$};
\node at (1.65,0.5) {\tiny $r-j$};
\node at (3.25,0.5) {\tiny $r-j+1$};
\node at (4,-0.5) {\tiny $\cdots$};
\node at (5,0.5) {\tiny $r$};
\node at (7,0.5) {\tiny $\overline{r}$};
\node at (8,-0.5) {\tiny $\cdots$};
\node at (8.65,0.5) {\tiny $\overline{r-j+1}$};
\node at (10.25,0.5) {\tiny $\overline{r-j}$};
\node at (11,-0.5) {\tiny $\cdots$};
\node at (12,0.5) {\tiny $\overline{1}$};
\node at (12.5,-0.5) {;};
\end{tikzpicture}
\begin{tikzpicture}[x=0.65cm,y=0.65cm]
\draw[-] (0,0)-- (0,-1);
\draw[-] (2,0)-- (2,-1);
\draw[-] (3,0).. controls(4,-0.5).. (5,0);
\draw[-] (4,0.5)-- (4,-1.5);
\draw[-] (3,-1).. controls(4,-0.5).. (5,-1);
\draw[-] (6,0)-- (6,-1);
\draw[-] (8,0)-- (8,-1);
\node at (-0.75,-0.5) {$e_0=$};
\node at (0,0.5) {\tiny $1$};
\node at (1,-0.5) {\tiny $\cdots$};
\node at (2,0.5) {\tiny $r-1$};
\node at (3,0.5) {\tiny $r$};
\node at (5,0.5) {\tiny $\overline{r}$};
\node at (6,0.5) {\tiny $\overline{r-1}$};
\node at (7,-0.5) {\tiny $\cdots$};
\node at (8,0.5) {\tiny $\overline{1}$};
\end{tikzpicture}
\caption{Generators of the Brauer algebra of type $C$, where $j\in\{1, \ldots, r-1\}$.} \label{Generators of Brauer diagram of type C}
\end{figure}
\end{center}
By [\cite{CLY}, Lemma 2.8, Theorem 1.1], we have 
\begin{align}\label{embedding map from CLY}
    s_j \longmapsto R_{r-j} R_{r+j},  \qquad &e_j \longmapsto E_{r-j} E_{r+j}, \qquad 1 \leq j \leq r-1,\\\nonumber \noindent
    s_0 \longmapsto R_r, \qquad &e_0 \longmapsto E_r,
\end{align}
define an injective $k$-algebra homomorphism 
\begin{equation} \label{embedding from CLY}
\B(C_r, \delta) \longrightarrow \B_{2r}(\delta)
\end{equation}
whose image is precisely the $k$-span of the $\sigma$-invariant Brauer diagrams. We identify $\B(C_r, \delta)$ with this subalgebra. 

Since $\sigma(R_{r-j}) =R_{r+j}$, and similarly $\sigma(E_{r-j}) =E_{r+j}$. Hence the products $R_{r-j}R_{r+j}$ and $E_{r-j}E_{r+j}$ are invariant under the reflection. The elements $R_r$ and $E_r$ are also fixed by $\sigma$. In terms of our bar notation, $\overline{r-j+1}=r+j$ and $\overline{r-j}= r+j+1$. Thus $s_j$ interchanges the two vertices within each of the pairs $(r-j, r-j+1)$ and $( \overline{r-j+1}, \overline{r-j})$, while $e_j$ joins the vertices of each pair horizontally in both rows. The generators $s_0$ and $e_0$ involve the central pair $r$, $\overline{r}$, as shown in Figure \ref{Generators of Brauer diagram of type C}.

Finally, $\B(C_r,\delta)$ contains two natural $k$-subalgebras. The subalgebra generated by $\{s_j:0 \leq j \leq r-1\}$ is isomorphic to the group algebra $k W_r$, where $W_r$ is the hyperoctahedral group. The subalgebra generated by $\{e_j:0 \leq j \leq r-1\}$ is isomorphic to a Temperley-Lieb algebra of type $B_r$ [\cite{Dieck}, Chapter 4, Section 8], with parameters $(d, D, F)=(\delta^2, \delta, \delta)$.

\subsection{The space $U^{\otimes r}= (V \otimes V)^{\otimes r}$}
With the notation of Section \ref{SEC: Preliminaries}, let $U=V \otimes V$. Define a bilinear form $\beta_U$ on $U$ by
\[
\beta_U (v \otimes w, v' \otimes w')=\beta(v, v') \beta (w,w') \text{ for all } v,w,v',w' \in V.
\]
Then $\{u_{ab}=v_a \otimes v_b: 1 \leq a,b \leq n\}$ is an orthonormal basis of $U$. In particular, $\beta_U$ is symmetric and nondegenerate. Set $\Omega_U=\sum\limits_{a,b=1}^{n} u_{a,b}\otimes u_{a,b} \in U \otimes U$. For a multi-index $\pmb{i}=(a_1,b_1, \ldots, a_r,b_r) \in \{1, \ldots, n\}^{2r}$, write $u_{\pmb{i}}=u_{a_1b_1} \otimes \cdots \otimes u_{a_r b_r}$. The set $\{u_{\pmb{i}}: \pmb{i}\in \{1, \ldots, n\}^{2r}\}$ form a basis of $U^{\otimes r}$. Let $W=V^{\otimes 2r}$. The following lemma identifies the two factors of the $j$-th copy of $U$ in positions $j$ and $\overline{j}$ of $W$, respectively.

\begin{lemma}\label{2r fold tensor space V iso to r fold tensor space U}
There is a $k$-linear isomorphism $F:U^{\otimes r} \longrightarrow W$ defined on basis elements by 
\[
F\big ((v_{a_1} \otimes v_{b_1}) \cdots \otimes (v_{a_r} \otimes v_{b_{r}} ) \big)= (v_{a_1} \otimes \cdots \otimes v_{a_{r}}) \otimes (v_{b_{r}} \otimes \cdots  \otimes v_{b_{1}})
\]
\end{lemma}
\begin{proof}
    Since $\{(v_{a_1}\otimes v_{b_1}) \otimes \cdots \otimes (v_{a_r} \otimes v_{b_r}):1 \leq a_i,b_i \leq n\}$ is a basis of $U^{\otimes r}$, it determines uniquely a $k$-linear map $F$. Define a $k$-linear map $G: W \longrightarrow U^{\otimes r}$ on basis elements by 
    \[
    G(v_{a_1} \otimes \cdots \otimes v_{a_r} \otimes v_{b_r} \otimes \cdots \otimes v_{b_1})= (v_{a_1} \otimes v_{b_1}) \otimes \cdots \otimes (v_{a_r}\otimes v_{b_r}),
    \]
    and hence $GF= \mathrm{Id}_{U^{\otimes r}}$. Similarly, for every basis element of $W$, $FG= \mathrm{Id}_W$. Thus $G=F^{-1}$, and $F$ is a $k$-linear isomorphism. Hence $U^{\otimes r} \cong W = V^{\otimes 2r}$.
\end{proof}

Define two endomorphisms $\tau, c \in \End_k(U)$  by 
\[
\tau (v \otimes w)= w \otimes v \quad \text{ and } \quad c(v \otimes w)= \beta(v,w) \Omega_V,
\]
for all $v,w \in V$. The linear maps $\tau$ and $c$ are, respectively, called the flip map and the contraction-insertion map. 

\begin{lemma} \label{tau and c are selfadjoint w rt betaU}
    The operators $\tau$ and $c$ satisfy 
    \[
    \tau^2=1_U, \quad c^2=nc, \quad \tau c= c\tau =c.
    \]
    Moreover, both $\tau$ and $c$ are self-adjoint with respect to $\beta_U$. 
\end{lemma}
\begin{proof}
    Since $\tau$ is a flip map, $\tau^2=1_U$. Next, we have 
    \[
    c(\Omega_V)= \sum_{i=1}^n c(v_i \otimes v_i)=\sum_{i=1}^{n} \beta(v_i, v_i) \Omega_V= n \Omega_V.
    \]
    Therefore, for $v \otimes w \in U$, we have 
    \[
    c^2(v \otimes w)= \beta(v,w) c(\Omega_V)= n\beta(v,w) \Omega_V= nc(v \otimes w).
    \]
    Since $\Omega_V$ is invariant under $\tau$, and $\beta$ is symmetric, we obtain $\tau c= c\tau =c$. 

    It remains to show that $\tau$ and $c$ are self-adjoint with respect to $\beta_U$. For $v,w, v',w' \in V$, 
    \[
    \beta_U\big( \tau(v \otimes w), v' \otimes w'\big)= \beta(w,v') \beta(v,w')= \beta_U(v \otimes w, w' \otimes v')=\beta_U(v \otimes w, \tau(v' \otimes w')).
    \]
    Hence $\tau$ is self-adjoint. We observe that $\beta_U( \Omega_V, v' \otimes w') = \sum_{i=1}^n \beta(v_i,v') \beta(v_i, w')= \beta(v',w')$. Therefore,
   \begin{align*}
        \beta_U\big( c(v \otimes w), v' \otimes w'\big)&= \beta(v,w) \beta_U( \Omega_V, v' \otimes w')\\
        &= \beta(v,w) \beta(v',w')\\
        &= \beta_U(v \otimes w, \Omega_V)\beta(v',w')\\
        &=\beta_U\big(v\otimes w, c(v'\otimes w')\big)
   \end{align*}
   for all $v,w,v',w'  \in V$, and thus $c$ is self-adjoint.   
\end{proof}

\subsection{The right action of $\B(C_r, n)$}\label{the right action of type C}

We now define a right action of $\B(C_r, n)$ on $U^{\otimes r}$ which is compatible, under the isomorphism $F: U^{\otimes r} \longrightarrow W= V^{\otimes 2r}$ (given in Lemma \ref{2r fold tensor space V iso to r fold tensor space U}), with the natural right action of the classical Brauer algebra $\B_{2r}(n)$ on $W=V^{\otimes 2r}$. 

Recall from (\ref{embedding map from CLY}) that, when $\delta =n$, that there is an algebra homomorphism $\phi: \B(C_r, n) \longrightarrow \B_{2r}(n)$ given on the generators by 
\begin{align}\label{phi send the generator of type C to Brauer}
    \phi(s_j)= R_{r-j}R_{r+j}, &\qquad \phi(e_j)= E_{r-j}E_{r+j}\\
    \phi(s_0)=R_r, & \qquad \phi(e_0) = E_r,
\end{align} 
where $1 \leq j \leq r-1$. Using this isomorphism $F$, we define the right action of $\B(C_r, n)$ on $U^{\otimes r}$ by $F(u \cdot d)= F(u) \phi(d)$, for all $u \in U^{\otimes r}$ and $d \in \B(C_r,n)$. Equivalently, 
\[
u \cdot d= F^{-1} \big( F(u)\cdot \phi(d)\big).
\]
\begin{lemma}\label{action for s_j}
  For $1 \leq j \leq r-1$, the action of $s_j$ on $U^{\otimes r}$ is given by 
  \[
  u \cdot s_j= u_{a_1b_1} \otimes \cdots \otimes u_{a_{r-j-1}b_{r-j-1}} \otimes u_{a_{r-j+1}b_{r-j+1}} \otimes u_{a_{r-j}b_{r-j}} \otimes u_{a_{r-j+2}b_{r-j+2}} \otimes \cdots \otimes u_{a_rb_r}.
  \]
  In particular, $s_j$ interchanges the $(r-j)$-th and $(r-j+1)$-th tensor factors of $U^{\otimes r}$.
\end{lemma}
\begin{proof}
    Recall that $\phi(s_j)=R_{r-j}R_{r+j}$, and the tensor positions in $W=V^{\otimes 2r}$ are labeled by $1, \ldots r, \overline{ r}, \ldots, \overline{1}$. Under $F$, we have $F(u)= v_{a_1} \otimes \cdots \otimes v_{a_r} \otimes v_{b_r} \otimes \cdots \otimes v_{b_1}$. The generator $R_{r-j}$ interchanges the positions $r-j$ and $r-j+1$, and hence swaps $v_{a_{r-j}}$ and $v_{a_{r-j+1}}$. The generator $R_{r+j}$ interchanges the corresponding mirror positions $\overline{ r-j+1}$ and $\overline{r-j}$, and hence swaps $v_{b_{r-j+1}}$ and $v_{b_{r-j}}$. Thus, 
    \begin{align*}
        F(u) \cdot R_{r-j} R_{r+j}=& \big(v_{a_1} \otimes \cdots \otimes v_{a_{r-j-1}} \otimes (v_{a_{r-j+1}} \otimes v_{a_{r-j}}) \otimes v_{a_{r-j+2}} \otimes \cdots \otimes v_{a_r}\big)\\
        &\otimes \big(v_{b_r} \otimes \cdots \otimes v_{b_{r-j+2}} \otimes (v_{b_{r-j}} \otimes v_{b_{r-j+1}}) \otimes v_{b_{r-j-1}} \otimes \cdots \otimes v_{b_1}\big)\\
        =&F\big( u_{a_1b_1} \otimes \cdots \otimes u_{a_{r-j+1}b_{r-j+1}} \otimes u_{a_{r-j}b_{r-j}} \otimes \cdots \otimes u_{a_rb_r} \big).
    \end{align*}
    Applying $F^{-1}$, we obtain the required formula. 
\end{proof}
\begin{lemma}\label{action for e_j}
    For $1 \leq j \leq r-1$, the action of $e_j$ on $U^{\otimes r}$ is given by 
    \[
    u \cdot e_j= \beta_U(u_{a_{r-j}b_{r-j}}, u_{a_{r-j+1}b_{r-j+1}})\big( u_{a_1b_1} \otimes \cdots \otimes u_{a_{r-j-1}b_{r-j-1}}\otimes \Omega_U \otimes u_{a_{r-j+2}b_{r-j+2}}\otimes \cdots \otimes u_{a_rb_r}\big),
    \]
    where $\Omega_U\in U \otimes U$ occupies the $(r-j)$-th and $(r-j+1)$-th tensor positions.
\end{lemma}
\begin{proof}
    The generator $E_{r-j}$ contracts the tensor factors in positions $(r-j)$ and $(r-j+1)$, say $v_{a_{r-j}}$ and $v_{a_{r-j+1}}$, and inserts $\Omega_V$ in these two positions. Similarly $E_{r+j}$ contracts the tensor factors in the corresponding mirror positions $\overline{r-j+1}$ and $\overline{r-j}$, say $v_{b_{r-j+1}}$ and $ v_{b_{r-j}}$, and inserts $\Omega_V$ in these positions. Hence, the scalar arising from the two contractions is 
    \[
    \beta ( u_{a_{r-j}}, v_{a_{r-j+1}}) \beta( u_{b_{r-j+1}}, v_{b_{r-j}})= \beta_U(v_{a_{r-j}b_{r-j}}, v_{a_{r-j+1}b_{r-j+1}}). 
    \]
    Moreover, the two insertions give $\Omega_V \otimes \Omega_V=\sum\limits_{p,q=1}^n v_p \otimes v_p \otimes v_q \otimes v_q$ in the positions $r-j$, $r-j+1$, $\overline{r-j+1}$ and $\overline{r-j}$, respectively. Since $F^{-1}$ pairs the positions $r-j$ with $\overline{r-j}$ and $r-j+1$ with $\overline{r-j+1}$, we obtain
    \[
    F^{-1}(\Omega_V \otimes \Omega_V)= \sum\limits_{p,q=1}^n(v_p \otimes v_q) \otimes (v_p \otimes v_q)=\Omega_U.
    \]
    Therefore, by applying the $F^{-1}$, we prove our claim. 
\end{proof}
\begin{lemma}\label{action for s_0}
    The action of $s_0$ on $U^{\otimes r}$ is given by 
    \[
    u \cdot s_0= u_{a_1b_1} \otimes \cdots \otimes u_{a_{r-1}b_{r-1}} \otimes \tau(u_{a_rb_r}).
    \]
\end{lemma}
\begin{proof}
    The generator $R_r$ interchanges the two central positions $r$ and $\overline{r}$, containing $v_{a_r}$ and $v_{b_r}$, respectively. Hence 
    \[
    F(u) \cdot R_r= v_{a_1} \otimes \cdots \otimes v_{a_{r-1}} \otimes (v_{b_r} \otimes v_{a_r}) \otimes v_{b_{r-1}} \otimes \cdots\otimes v_{b_1}.
    \]
    Since $\tau(u_{a_r b_r})= \tau(v_{a_r} \otimes v_{b_r})= v_{b_r}\otimes v_{a_r}$, we have $F(u)\cdot R_r= F(u_{a_1b_1} \otimes \cdots \otimes u_{a_{r-1}b_{r-1}} \otimes \tau(u_{a_rb_r}))$. Therefore, the proof follows by applying $F^{-1}$.
\end{proof}
\begin{lemma}\label{action for e_0}
    The action of $e_0$ on $U^{\otimes r}$ is given by 
    \[
    u \cdot e_0= u_{a_1b_1} \otimes \cdots \otimes u_{a_{r-1}b_{r-1}} \otimes c(u_{a_rb_r}).
    \]
\end{lemma}
\begin{proof}
    The generator $E_r$ contracts the tensor factors in the two central positions $r$ and $\overline{r}$, namely $v_{a_r}$ and $v_{b_r}$, and inserts $\Omega_V$ in these positions. Therefore 
    \[
    F(u) \cdot E_r=\beta(v_{a_r}, v_{b_r})( v_{a_1} \otimes \cdots \otimes v_{a_{r-1}} \otimes \Omega_V \otimes v_{b_{r-1}} \otimes \cdots\otimes v_{b_1}).
    \]
    Since $c(u_{a_r b_r})= c(v_{a_r} \otimes v_{b_r})= \beta(v_{a_r}, v_{b_r}) \Omega_V$, we have $F(u)\cdot E_r= F(u_{a_1b_1} \otimes \cdots \otimes u_{a_{r-1}b_{r-1}} \otimes c(u_{a_rb_r}))$. Applying $F^{-1}$ gives the required formula. 
\end{proof}
Finally, the right action of $\B(C_r,n)$ on $U^{\otimes r}$ is given by the actions of its generators described in Lemma \ref{action for s_j}, Lemma \ref{action for e_j}, Lemma \ref{action for s_0}, and Lemma \ref{action for e_0}. Under the isomorphism $F: U^{\otimes r} \longrightarrow W$, this corresponds to the right action on $W$ defined by $w \cdot d:= w \cdot \phi(d)$, where the right action on the right is that of $\B_{2r}(n)$. This right action induces a $k$-algebra homomorphism
\[
\Psi_W:\B(C_r,n)^{\mathrm{op}} \longrightarrow \End_k(W).
\]
defined by $\Psi_W(d)(w)= w \cdot d$, for $d \in \B(C_r, n)$ and $w \in W$. For $d_1, d_2 \in \B(C_r,n)$ and $w \in W$, 
\[
\Psi_W(d_1 d_2)(w)= w \cdot (d_1d_2)= (w \cdot d_1) \cdot d_2= \Psi_W(d_2) \Psi_W(d_1) (w).
\]
Thus $\Psi_W(d_1 d_2)= \Psi_W(d_2) \Psi_W(d_1)$. The diagram anti-involution $d \mapsto d^*$ fixes the generators of $\B(C_r,n)$ and identifies this algebra with its opposite algebra (see [\cite{CLY}, Proposition 4.2]). Therefore, composing this anti-involution with $\Psi_W$ gives a representation  
\[
\Psi_W:\B(C_r,n) \longrightarrow \End_k(W), \qquad d \longmapsto \Psi_W(d^*).
\]

\section{Decomposition of $U^{\otimes r}$} \label{SEC: decomposition of tensor spaces}

Motivated by the actions of $s_0$ and $e_0$, we first study the orthogonal decomposition of $U=V \otimes V $ determined by $\tau$ and $c$. We use this decomposition to construct the algebraic group $\mathfrak{G}$ and identify it as a product of orthogonal groups. We then show that the diagonal action of $\mathfrak{G}$ on $U^{\otimes r}$ commutes with the right action of $\B(C_r,n)$. 

Since $\tau^2=\mathrm{Id}_U$, the space $U$ decomposes into the $+1$ and $-1$ eigen spaces of $\tau$. These are precisely the symmetric and alternating tensor spaces: 
\[
\mathrm{Sym}^2(V):= \{z \in U: \tau(z)=z\} \text{ and } \Lambda^2(V):= \{z \in U: \tau (z)=-z\}.
\]
Thus, we write $ U= \Sym^2(V) \oplus \Lambda^2(V)$. We now refine the symmetric part using the bilinear form $\beta$. A tensor $u= \sum\limits_{a,b=1}^n \lambda_{a,b} v_a \otimes v_b$ belongs to $ \Sym^2(V)$ precisely when $\lambda_{a,b}=\lambda_{b,a}$ for all $a,b$. Since the basis is orthonormal, $c(u)= (\sum_{a=1}^n \lambda_{a,a}) \Omega_V$. We define the traceless symmetric tensor space by
\[
\Sym_0^2(V):= \Big\{ u= \sum_{a,b=1}^n \lambda_{a,b}v_a \otimes v_b \in \Sym^2(V):\sum\limits_{a=1}^n \lambda_{a,a}=0 \Big\}.
\]
Since $\Omega_V \neq 0$, we obtain $\Sym_0^2(V)= \Sym^2(V) \cap \ker c$. From now on, we assume that $\ch k \nmid 2n$ unless stated otherwise.
\begin{proposition}\label{decomp of Sym2(V)}
    We have $\Sym^2(V)= k \Omega_V \oplus \Sym_0^2(V)$. 
\end{proposition}
\begin{proof}
    Since $\tau(\Omega_V)= \Omega_V$, we have $k \Omega_V \subseteq \Sym^2(V)$. Let $u \in \Sym^2(V)$. Write $c(u)= \lambda \Omega_V$ for some $\lambda \in k$. Since $c(\Omega_V)= n \Omega_V$, we have 
    \[
    c\big(u- \frac{\lambda}{n} \Omega_V\big)= c(u) - \frac{\lambda}{n} c(\Omega_V)=0. 
    \]
    Moreover $\tau\big(u- \frac{\lambda}{n} \Omega_V \big)=u- \frac{\lambda}{n} \Omega_V$, which implies $u- \frac{\lambda}{n} \Omega_V \in \Sym^2(V)$. Therefore $\Sym^2(V) = k \Omega_V + \Sym_0^2(V)$. It remains to show that this sum is direct. Let $u \in k \Omega_V \cap \Sym_0^2(V)$. Then $u= a \Omega_V$ for some $a \in k$. Again $u \in \Sym_0^2(V)$, 
    \[
    0=c(u)= ac(\Omega_V)= an \Omega_V.
    \]
    Since $n$ is an invertible in $k$ and $\Omega_V \neq 0$, it follows that $a=0$. Hence $k\Omega_V \cap \Sym_0^2(V)=\{0\}$, which proves the proposition.
\end{proof}

Set $U_0:= k\Omega_V$, $U_+:= \Sym_0^2(V)$ and $U_-:= \Lambda^2(V)$. By Proposition \ref{decomp of Sym2(V)}, we finally obtain 
\[
U=U_0 \oplus U_+ \oplus U_-.
\]
\begin{proposition}\label{Orgonal decomposition of U}
    Let $\ch~k \neq 2n$. The decomposition of $U$ is orthogonal with respect to $\beta_U$. 
    \[
    U=U_0 \perp U_+ \perp U_-.
    \]
    The corresponding orthogonal projections are 
    \[
    p_0=\frac{1}{n}c, \quad p_+= \frac{1_U+\tau}{2}-\frac{1}{n}c, \text{ and } p_-=\frac{1_U-\tau}{2}. 
    \]
\end{proposition}
\begin{proof}
    We now show that this direct sum is orthogonal. Let $u_1 \in \Sym^2(V)$ and $u_2 \in \Lambda^2(V)$. Using the fact that $\tau $ is self-adjoint with respect to $\beta_U$ from Lemma \ref{tau and c are selfadjoint w rt betaU}, we have 
    \[
    \beta_U(u_1,u_2)= \beta_U(\tau(u_1), u_2) = \beta_U(u_1, \tau(u_2))= -\beta_U(u_1, u_2).
    \]
    Since $\ch~k\neq 2$, we get $\beta_U(u_1,u_2)=0$. Thus, $\Sym^2(V) \perp \Lambda^2(V)$. 

    It remains to show that $k \Omega_V \perp \Sym_0^2(V)$. Let $u \in \Sym_0^2(V)$. Then $c(u)=0$, and also $c(\Omega_V)=n \Omega_V$. By Lemma \ref{tau and c are selfadjoint w rt betaU}, we have $\beta_U(c(\Omega_V), u)= \beta_U(\Omega_V, c(u))$. Therefore, $n \beta_U(\Omega_V, u)=0$. Since $n$ is an invertible in $k$, $\beta_U(\Omega_V, u)=0$. Thus, the claim follows. Combining the above two relations, we obtain 
    \[
    U= U_0 \perp U_+ \perp U_-.
    \]

    The linear map $\frac{1}{n}c$ acts as the identity on $U_0$. It is clear that $c$ vanishes on $U_+$. If $u \in U_-$, then by Lemma \ref{tau and c are selfadjoint w rt betaU}
    \[
    c(u)= c(\tau(u))= c(-u)=-c(u).
    \]
    This implies $c$ vanishes on $U_-$. Therefore, $p_0= \frac{1}{n}c$ is the projection onto $U_0$. Since $\frac{1_U+\tau}{2}$ is the projection onto $\Sym^2(V)=U_0 \oplus U_+$, we obtain the projection $p_+=\frac{1_U+\tau}{2}-\frac{1}{n}c$ onto $U_+$. Finally $p_-= \frac{1_U-\tau}{2}$ is the projection onto $U_-$. 
\end{proof}
Define the index set $I:= \{ 0,+,-\}$. The restrictions of $\tau$ and $c$ to these summands are 
\[
\tau|_{U_0}= \Id_{U_0}, \quad \tau|_{U_+}= \Id_{U_+} \quad \tau|_{U_-}= -\Id_{U_-}, \qquad \text{ and } \qquad
c|_{U_0}= n\Id_{U_0}, \quad c|_{U_+}= 0, \quad c|_{U_-}=0.
\]
This motivates us to define the following subgroup of the orthogonal group 
\[
\mathfrak{G}:= \big\{g \in \Or(U, \beta_U): g \tau = \tau g, gc=cg \big\}.
\]
We now determine the structure of $\mathfrak{G}$. 
\begin{proposition}\label{G is iso to direct product of}
    The restriction map $g \mapsto (g|U_0, g|U_+, g|U_-)$ gives an isomorphism
    \[
    \mathfrak{G} \cong \Or(U_0, \beta_U|_{U_0}) \times \Or(U_+, \beta_U|_{U_+}) \times \Or(U_-, \beta_U|_{U_-}).
    \]
\end{proposition}
\begin{proof}
    With respect to the orthogonal decomposition $U= U_0 \oplus U_+ \oplus U_-$, $\tau$ and $c$ have block matrices 
    \[
    \tau=
    \begin{pmatrix}
    I_{U_0} & 0 &0\\ 
    0 & I_{U_+} &0\\
    0 & 0& -I_{U_-}        
    \end{pmatrix},  \qquad \text{ and } \qquad c=
    \begin{pmatrix}
        nI_{U_0} &0 &0 \\
        0 &0 &0\\
        0&0 &0
    \end{pmatrix}.
    \]
    Let $g \in \mathfrak{G}$. We can write $g$ in block form as 
    \[
    g= \begin{pmatrix}
        g_{00} &g_{0+} &g_{0-}\\
        g_{+0} &g_{++} &g_{+-}\\
        g_{-0} &g_{-+} &g_{--}
    \end{pmatrix},
    \]
    where $g_{\delta \epsilon}: U_{\epsilon} \longmapsto U_{\delta}$, for $\delta, \epsilon \in I$. Since $g\tau=\tau g$, we have 
    \[
    g\tau= \begin{pmatrix}
        g_{00} &g_{0+} & -g_{0-}\\
        g_{+0} &g_{++} & -g_{+-}\\
        g_{-0} &g_{-+} & -g_{--} 
    \end{pmatrix}\qquad \text{ and } \qquad \tau g=
    \begin{pmatrix}
        g_{00} &g_{0+} &g_{0-}\\
        g_{+0} &g_{++} &g_{+-}\\
        -g_{-0} &-g_{-+} &-g_{--}
    \end{pmatrix}.
    \]
    Comparing corresponding blocks and using since $\ch~k\neq 2$, we obtain $g_{0-}= g_{+-}= g_{-0}=g_{-+}=0$. Thus $ g=\begin{pmatrix}
        g_{00} &g_{0+} &0\\
        g_{+0} &g_{++} &0\\
        0&0&g_{--}
    \end{pmatrix}.$ 

    We now use the condition $gc=cg$. From the above $g$, 
    \[
    gc= \begin{pmatrix}
       ng_{00} &0&0\\
       ng_{+0} &0&0\\
        0&0&0  
    \end{pmatrix} \qquad \text{ and }\qquad cg= 
    \begin{pmatrix}
        ng_{00} &ng_{0+} &0\\
        0&0 &0\\
        0&0&0
    \end{pmatrix}.
    \]
    Since $n \neq 0$ in $k$, it follows that $g_{0+}= g_{+0}=0$. Therefore, $g= \begin{pmatrix}
        g_{00} &0 &0\\
        0&g_{++} &0\\
        0&0&g_{--}
    \end{pmatrix}$. Thus, each $g \in \mathfrak{G}$ preserves each of these summands, $g(U_0)=U_0$, $g(U_+)=U_+$, and $g(U_-)=U_-$. Since $g \in \Or(U, \beta_U)$, its restrictions preserve the corresponding restricted bilinear forms. Hence $g_{00} \in \Or(U_0, \beta_U|_{U_0}), \quad g_{++} \in \Or(U_+, \beta_U|_{U_+}),$ and $ \quad g_{--} \in \Or(U_-, \beta_U|_{U_-}).$ Hence 
    \[
    \mathfrak{G} \subseteq \Or(U_0)\times \Or(U_+) \times \Or(U_-).
    \]
    Conversely, let $(g_0, g_+, g_-) \in \Or(U_0)\times \Or(U_+) \times \Or(U_-)$, and define $g=\begin{pmatrix}
        g_0 &0 &0\\
        0& g_+ & 0\\
        0&0& g_-
    \end{pmatrix}$. Since $U= U_0\perp U_+ \perp U_-$, for $u= u_0 +u_+ +u_-$ and $u'= u_0' +u_+'+ u_-' $, 
    \[
    \beta_U(gu, gu')= \sum_{\epsilon\in I} \beta_U(g_{\epsilon}u_{\epsilon}, g_{\epsilon} u_{\epsilon}')= \sum_{\epsilon \in I} \beta_U(u_{\epsilon}, u_{\epsilon}')= \beta_U(u,u').
    \]
    Hence $g= g_0\oplus g_+ \oplus g_- \in \Or(U, \beta_U)$. Since $\tau$ and $c$ act by scalars on each summand, we have $g\tau =\tau g$ and $gc=cg$. Thus $g \in \mathfrak{G}$. Finally we have $\Or(U_0) \times \Or(U_+) \times \Or(U_-) \subseteq \mathfrak{G}$. 
    \end{proof}
    We first determine the orthogonal group corresponding to the one-dimensional summand $U_0$. Define $C_2$ as the cyclic group $\{1,-1\}$, under multiplication.
\begin{lemma}\label{O(omegav) cong C2}
    We have $\mathrm{O}(k \Omega_V, \beta_U|_{k \Omega_V}) \cong C_2$.
\end{lemma}
\begin{proof}
    Since $U_0=k \Omega_V$ is one dimensional, every element $g \in \mathrm{O}(U_0, \beta_U|_{U_0})$ is of the form $g (\Omega_V)= a \Omega_V$ for some $a \in k^*$, and $\beta_U(g \Omega_V, g \Omega_V)= \beta_U(\Omega_V, \Omega_V)$. Thus $a^2 \beta_U(\Omega_V,\Omega_V)= \beta_U(\Omega_V, \Omega_V)$. On the other hand, $\beta_U(\Omega_V, \Omega_V)= \sum_{i,j=1}^{n} \beta(v_i, v_j) \beta(v_i, v_j)=n(\neq 0) \in k$. It follows that $a^2n= n$. Since $n \neq 0$, this gives $a^2=1$, so $a=1$ or $a=-1$. Thus,
    \[
    \mathrm{O}(U_0, \beta_U|_{U_0}) = \left \{1_{U_0},-1_{U_0} \right\} \cong C_2. 
    \]
\end{proof}
We now determine the remaining two factors in the decomposition of $\mathfrak{G}$. Since $\dim_kV=n$, we have $ \dim \Sym^2(V)= \frac{n(n+1)}{2}$ and then $\dim U_+=\dim \Sym_0^2(V)= \frac{n(n+1)}{2}-1$. Similarly $\dim U_-= \dim \Lambda^2(V)=\frac{n(n-1)}{2}$. The restrictions of $\beta_U$ to $U_+$ and $U_-$ are nondegenerate because the decomposition of $U$ is orthogonal and $\beta_U$ is nondegenerate. Choosing orthonormal bases of these spaces gives
\[
\Or(U_+, \beta_U|_{U_+}) \cong \Or_{\frac{n(n+1)}{2}-1}(k) \qquad \text{ and } \qquad \Or(U_-, \beta_U|_{U_-}) \cong \Or_{\frac{n(n-1)}{2}}(k).
\]
Therefore, combining these isomorphisms with Proposition \ref{G is iso to direct product of} and Lemma \ref{O(omegav) cong C2}, we obtain the following. 
\begin{corollary}\label{G is isomorphic to C2 times O times O}
    If $\ch~k \neq 2n$, then $\mathfrak{G} \cong C_{2} \times \Or_{\frac{n(n+1)}{2}-1}(k) \times \Or_{\frac{n(n-1)}{2}}(k)$. 
    Here $\Or_0(k)$ is understood to be the trivial group. 
\end{corollary}

Now we define the action of $\mathfrak{G}$ on $U^{\otimes r}$. Since $\mathfrak{G}\subseteq \mathrm{GL(U)}$, every $g \in \mathfrak{G}$ acts diagonally on $U^{\otimes r}$. Define 
\[
\Phi_U: \mathfrak{G} \longrightarrow \mathrm{GL}(U^{\otimes r})
\]
by $\Phi_U(g)=g^{\otimes r}$. Explicitly, 
\[
\Phi_U(g) ( u_{a_1,b_1} \otimes \cdots \otimes u_{a_{r},b_r})= g(u_{a_1,b_1}) \otimes \cdots \otimes g(u_{a_r,b_r}).
\]
Since $(gh)^{\otimes r}=g^{\otimes r}h^{\otimes r}$ for all $g,h\in\mathfrak{G}$, the map $\Phi_U$ defines a representation of $\mathfrak G$ on $U^{\otimes r}$. 

Recall the $k$-linear isomorphism $F: U^{\otimes r} \longrightarrow W$ from Lemma \ref{2r fold tensor space V iso to r fold tensor space U}. We translate the diagonal action of $\mathfrak{G}$ from $U^{\otimes r}$ to $W$ by defining 
\[
\Phi_W: \mathfrak{G} \longrightarrow \Gl(W)
\] 
by $\Phi_W(g)= F g^{\otimes r} F^{-1}$. Equivalently, the following diagram commutes:
\[
\begin{tikzcd}
U^{\otimes r} \arrow[r, "g^{\otimes r}"] \arrow[d, "F"' ] & U^{\otimes r} \arrow[d, "F"] \\
W \arrow[r, "\Phi_W(g)"'] & W
\end{tikzcd}
\]
Extending linearly, we obtain a $k$-algebra homomorphism 
\[
\Phi_W: k\mathfrak{G} \longrightarrow \End_k(W).
\]
Its image is $\Phi_W(k \mathfrak{G})= \text{span }\left\{ \Phi_W(g): g \in \mathfrak{G}\right\}$. 
\begin{proposition}\label{Both the action commutes each other}
    The left action of $\mathfrak{G}$ on $W$ commutes with the right action of $\B(C_r, n)$. In particular, 
    \[
    \Phi_W(g) \Psi(d)= \Psi(d) \Phi_W(g),
    \]
    for every $g \in \mathfrak{G}$ and $d \in \B(C_r, n)$. 
\end{proposition}
\begin{proof}
    It is enough to prove that for every $g \in\mathfrak{G}$, $\Phi_U(g)=g^{\otimes r}$ commutes with the actions of the generators $\{s_0, s_j,e_0, e_j : 1 \leq j \leq r-1\}$ of $\B(C_r, n)$. Let $u \in U^{\otimes r}$. For $1\leq j\leq r-1$, the generator $s_j$ interchanges the $(r-j)$-th and $(r-j+1)$-th tensor factors. Since $g^{\otimes r}$ applies the same map $g$ to every tensor factor, 
    \[
    g^{\otimes r} (u \cdot s_j)= g^{\otimes r}(u) \cdot s_j.
    \]
    Next, the action of $e_j$ is given by contraction with respect to $\beta_U$ and insertion of $\Omega_U$. Since $g\in\mathrm{O}(U,\beta_U)$, we have $\beta_U(gx,gy)= \beta_U(x,y)$ for all $x,y \in U$ and $(g \otimes g)(\Omega_U)= \Omega_U$. Thus, $g$ preserves both contraction and insertion of the action of $e_j$.
     Therefore, 
    \[
    g^{\otimes r} (u \cdot e_j)= g^{\otimes r}(u) \cdot e_j.
    \]
    For $s_0$, its action on the last tensor factor is given by $\tau$. Since $g\in\mathfrak G$, we have $g\tau=\tau g$. Consequently,
    \[
    g^{\otimes r} (u \cdot s_0)= g^{\otimes r}(u) \cdot s_0.
    \]
    Similarly, the action of $e_0$ on the last tensor factor is via $c$. Since $gc=cg$, we obtain
    \[
    g^{\otimes r} (u \cdot e_0)= g^{\otimes r}(u) \cdot e_0.
    \]
    Therefore $g^{\otimes r}$ commutes with the action of every $d \in \B(C_r,n)$ on $U^{\otimes r}$. Translating this equality through $F$ gives
    \[
    \Phi_W(g) \Psi(d)=\Psi(d) \Phi_W(g) .
    \]
    This proves the proposition.
\end{proof}
Consequently, the commuting actions of $\mathfrak{G}$ and $\B(C_r,n)$ on $W$ give the inclusions 
\[
\Phi_W(k \mathfrak{G}) \subseteq \End_{\B(C_r,n)}(W) \quad \text{ and }\quad \Psi(\B(C_r,n)^{\mathrm{op}})\subseteq \End_{k\mathfrak{G}}(W).
\]
Here $\End_{\B(C_r,n)}(W)=\{ T \in \End_k(W): T \Psi(d)= \Psi(d)T \text{ for every } d \in \B(C_r, n)\}$, and $\End_{k\mathfrak{G}}(W)=\{ T \in \End_k(W): T \Phi_W(g)= \Phi_W(g)T \text{ for every } g \in \mathfrak{G}\}$.
Our aim is to prove that the reverse inclusions hold, and to prove
\[
\Phi_W(k \mathfrak{G}) = \End_{\B(C_r,n)}(W) \quad \text{ and } \quad \Psi(\B(C_r,n)^{\mathrm{op}})= \End_{k\mathfrak{G}}(W).
\]
In particular, proving these equalities will show that the images of $\B(C_r, n)^{\mathrm{op}}$ and $k \mathfrak{G}$ are mutual centralizers in $\End_k(W)$. 


\section{Double centralizer property} \label{SEC: Double centralizer property}
Let $\A= \Psi_U(\B(C_r,n)^{\mathrm{op}})\subseteq \End_k(U^{\otimes r})$. In this section, our main goal is to show that $\End_{k \mathfrak{G}}(U^{\otimes r})\subseteq \A$. 

\subsection{Projections and block decomposition} The maps $\Psi_U(s_0)$ and $\Psi_U(e_0)$ act as $\tau$ and $c$, respectively, on the last tensor factor of $U^{\otimes r}$. Taking appropriate linear combinations of these maps and the identity gives the projections on the last tensor factor. By conjugating these projections by suitable place permutations obtained from  $s_j$'s gives the projections on every tensor position.

Recall that $I=\{0,+,-\}$ and $p_{\gamma}$, for $\gamma \in I$, are the projections from Proposition \ref{Orgonal decomposition of U}.

\begin{lemma} \label{projection arbitrary position}
    For $\gamma \in I$ and $1 \leq i \leq r$, define $p_{\gamma}^{(i)}:=\Id_U^{\otimes (i-1)} \otimes p_{\gamma} \otimes \Id_U^{\otimes (r-i)} \in \End_k(U^{\otimes r}). $ Equivalently, for arbitrary $x_1, \ldots, x_r \in U$, 
    \[
    p_{\gamma}^{(i)}(x_1 \otimes \cdots \otimes x_r)=x_1 \otimes \cdots \otimes x_{i-1} \otimes p_{\gamma} (x_i)\otimes x_{i+1} \otimes \cdots \otimes x_r.
    \]
    Then $p_{\gamma}^{(i)} \in \A$ for each $\gamma \in I$ and $1 \leq i \leq r$. 
\end{lemma}
\begin{proof}
     We first consider the last tensor position. Since $s_0$ and $e_0$ act on the last tensor factor by $\tau$ and $c$, respectively, we have 
     \[
     \Psi_U(s_0)= \Id_U^{\otimes (r-1)} \otimes \tau \qquad \text{ and } \qquad \Psi_U(e_0)=\Id_U^{\otimes (r-1)} \otimes c.
     \]
     Therefore, by the projections $p_0, p_+, p_-$ from Proposition \ref{Orgonal decomposition of U}, we obtain 
     \[
     p_0^{(r)}=\frac{1}{n}\Psi_U(e_0), \quad p_+^{(r)}=\frac{1}{2}\big(\Id_{U^{\otimes r}}+\Psi_U(s_0)\big )-\frac{1}{n}\Psi_U(e_0), \quad p_-^{(r)}=\frac{1}{2}\big(\Id_{U^{\otimes r}}-\Psi_U(s_0)\big).
     \]
     Hence $p_{\gamma}^{(r)}\in\mathcal{A}$ for every $\gamma \in I$. We now obtain the projection on an arbitrary tensor position. For $1\leq i<r$, define $S_{\pi_i}:=\Psi_U(s_{r-i}s_{r-i-1}\cdots s_1)$. Since the generators $s_j$ act as adjacent place permutations, $S_{\pi_i}$ moves the $i$-th tensor factor to the last position
     \[
     S_{\pi_i}(x_1 \otimes \cdots \otimes x_r)=(x_1 \otimes \cdots\otimes x_{i-1} \otimes x_{i+1} \otimes \cdots \otimes x_r \otimes x_i).
     \]
     Moreover, $S_{\pi_i}^{-1}= \Psi_U(s_1 s_2 \cdots s_{r-i}) \in \mathcal{A}$. We claim that $p_{\gamma}^{(i)} = S_{\pi_i}^{-1} p_{\gamma}^{(r)} S_{\pi_i}$. For $x_1, \ldots, x_r \in U$,  we have 
     \begin{align*}
     (S_{\pi_i}^{-1}p_{\gamma}^{(r)}S_{\pi_i})(x_1 \otimes \cdots\otimes x_r)&=(S_{\pi_i}^{-1}p_{\gamma}^{(r)}) (x_{1} \otimes \cdots \otimes x_{i-1} \otimes x_{i+1} \otimes \cdots \otimes x_r \otimes x_i)\\
     &= S_{\pi_i}^{-1}(x_1 \otimes \cdots \otimes x_{i-1} \otimes x_{i+1} \otimes \dots \otimes x_r \otimes p_\gamma(x_i))\\
     &=x_1 \otimes \dots \otimes x_{i-1} \otimes p_\gamma(x_i) \otimes x_{i+1} \otimes \cdots \otimes x_r\\
     &=p_{\gamma}^{(i)} (x_1 \otimes \cdots \otimes x_r).
     \end{align*}
     Since $S_{\pi_i}$, $S_{\pi_i}^{-1}$, $p_{\gamma}^{(r)} \in \A$, and $\A$ is an algebra, it follows that $p_{\gamma}^{(i)} \in \A$, for all $1 \leq i \leq r$ and $\gamma \in I$.
\end{proof}
Next we construct the projections onto the tensor summands. Define the index set $I^r=\{ \pmb{\epsilon}=(\epsilon_1, \ldots, \epsilon_r) : \text{ each } \epsilon_j \in I \text{ for } 1 \leq j \leq r\}$.
\begin{lemma}\label{P(epsilon) projection}
    For $\pmb{\epsilon}=(\epsilon_1, \ldots, \epsilon_r)\in I^{r}$, define 
    \[
    U_{\pmb{\epsilon}}:= U_{\epsilon_1} \otimes \cdots \otimes U_{\epsilon_r} \subseteq U^{\otimes r}\quad \text{ and } \quad P_{\pmb{\epsilon}}:= p_{\epsilon_1}^{(1)} \cdots p_{\epsilon_r}^{(r)} \in \End_k(U^{\otimes r}).
    \]
    Then $P_{\pmb{\epsilon}}\in \A$, and $P_{\pmb{\epsilon}}$ is the projection of $U^{\otimes r}$ onto $U_{\pmb{\epsilon}}$. These projections are pairwise orthogonal. Moreover, $\Id_{U^{\otimes r}} = \sum_{\epsi \in I^r} P_{\epsi}$ and $U^{\otimes r}= \bigoplus_{\pmb{\epsilon}\in I^r} U_{\pmb{\epsilon}}$.
\end{lemma}
\begin{proof}
    By Lemma \ref{projection arbitrary position}, $p_{\epsilon_i}^{(i)} \in \A$ for all $i$. Since $A$ is an algebra, we have $P_{\epsi}= p_{\epsilon_1}^{(1)} \cdots p_{\epsilon_r}^{(r)} \in \A$. The operators $p_{\epsilon_i}^{(i)}$ act on distinct tensor positions and therefore commute. Consequently, for $x_1, \dots, x_r \in U$ we have $P_{\epsi}(x_1 \otimes \dots \otimes x_r) = p_{\epsilon_1}(x_1) \otimes \dots \otimes p_{\epsilon_r}(x_r).$ Hence $P_{\epsi}= p_{\epsilon_1} \otimes \cdots \otimes p_{\epsilon_r}$. Since $\mathrm{Im}~ p_{\epsilon_i} = U_{\epsilon_i}$, this shows that $\mathrm{Im}~ P_{\epsi} \subseteq U_{\epsilon_1} \otimes \dots \otimes U_{\epsilon_r} = U_{\epsi}.$ Conversely, if $y_i \in U_{\epsilon_i}$, then $p_{\epsilon_i}(y_i) = y_i$. Hence $P_{\epsi}(y_1 \otimes \dots \otimes y_r) = y_1 \otimes \dots \otimes y_r.$ Hence, we obtain $\mathrm{Im} ~P_{\epsi} = U_{\epsi}.$ 
    
    Moreover, since each $p_{\epsilon_i}$ is idempotent,
    \[
    P_{\epsi}^2 = (p_{\epsilon_1}^{(1)})^2 \cdots (p_{\epsilon_r}^{(r)})^2 = P_{\epsi}.
    \]
    Thus $P_{\epsi}$ is a projection onto $U_{\epsi}$. We next show that these projections are mutually orthogonal. Let $\epsi, \delta \in I^r$. Since
    \begin{equation*}
        p_{\gamma} p_{\eta} = \begin{cases} p_\gamma, & \gamma = \eta, \\ 0, & \gamma \neq \eta, \end{cases}
    \end{equation*}
    we have
    \begin{equation*}
        P_{\epsi} P_{\bdel} = \Pi_{i=1}^r p_{\epsilon_i}^{(i)} p_{\delta_i}^{(i)} = \begin{cases} P_{\epsi}, & \epsi = \bdel, \\ 0, & \epsi \neq \bdel. \end{cases}
    \end{equation*}
    Since $p_0 + p_+ + p_- = \Id_U,$ we obtain 
    \begin{align*}
        \Id_{U^{\otimes r}} &= (p_0 + p_+ + p_-)^{\otimes r} \\
        &= \sum_{(\epsilon_1, \dots, \epsilon_r) \in I^r} p_{\epsilon_1} \otimes \dots \otimes p_{\epsilon_r}\\
        &= \sum_{\pmb{\epsilon} \in I^r} P_{\epsi}.
    \end{align*}
    The projections $P_{\epsi}$ are pairwise orthogonal and their sum is the identity. Therefore, their images give the direct-sum decomposition, $U^{\otimes r} = \bigoplus_{\epsi\in I^r} \mathrm{Im}~ P_{\epsi} = \bigoplus_{\epsi \in I^r} U_{\epsi}.$
\end{proof}
Next, we show that the above projections are compatible with the diagonal action of $\mathfrak{G}$. 
\begin{corollary}\label{P(epsilon) is G-equivariant}
    For every $\pmb{\epsilon} \in I^r$, $P_{\pmb{\epsilon}} \in \End_{k\mathfrak{G}}(U^{\otimes r})$. 
\end{corollary}
\begin{proof}
    By Lemma \ref{P(epsilon) projection}, $P_{\epsi} \in \A$. Proposition \ref{Both the action commutes each other}, via $F$, give $\A \subseteq \End_{k \mathfrak{G}}(U^{\otimes r})$. Thus $P_{\epsi}$ is $k \mathfrak{G}$-equivalent. In particular, its image $U_{\epsi}$ is a $k \mathfrak{G}$-submodule of $U^{\otimes r}$.
\end{proof}
The pairwise orthogonal projections $P_{\epsi}$ give a block decomposition of every $k\mathfrak{G}$-equivariant endomorphism of $U^{\otimes r}$ with respect to the decomposition of $U^{\otimes r}$. 
\begin{proposition}\label{block decomposition of T}
    Let $T \in \End_{k \mathfrak{G}}(U^{\otimes r})$. For $\pmb{\epsilon}, \pmb{\delta} \in I^r$, define $T_{\pmb{\delta},\pmb{\epsilon}}:=P_{\pmb{\delta}} TP_{\pmb{\epsilon}}\in \End_k(U^{\otimes r})$. Then $T_{\pmb{\delta},\pmb{\epsilon}}$ is $ \mathfrak{G}$-equivariant, maps $U_{\pmb{\epsilon}}$ into $ U_{\pmb{\delta}}$, vanishes on $U_{\pmb{\eta}}$ whenever $\pmb{\eta}\neq \epsi$. In particular 
    \[
    T_{\bdel, \epsi}|_{U_{\epsi}}\in \Hom_{k \mathfrak{G}}(U_{\epsi}, ~ U_{\bdel}). 
    \]
    Moreover, $T= \sum_{\pmb{\delta}, \pmb{\epsilon}\in I^r}T_{\pmb{\delta},\pmb{\epsilon}} = \sum_{\pmb{\delta}, \pmb{\epsilon}\in I^r} P_{\bdel} T P_{\epsi}$.
\end{proposition}
\begin{proof}
    By Lemma \ref{P(epsilon) is G-equivariant}, the projections $P_{\epsi}$ and $P_{\bdel}$ are $\mathfrak{G}$-equivariant for $\pmb{\epsilon}, \bdel \in I^r$. Therefore for $g \in \mathfrak{G}$, 
    \begin{align*}
        g^{\otimes r} T_{\bdel, \epsi} &= P_{\bdel}g^{\otimes r}  T P_{\epsi}\\
        &= P_{\bdel}Tg^{\otimes r}   P_{\epsi}\\
        &=  T_{\bdel, \epsi} g^{\otimes r}.        
    \end{align*}
    Thus $T_{\bdel, \epsi} \in \End_{k \mathfrak{G}}(U^{\otimes r})$.  

    Now let $x \in U_{\epsi}$. Since $P_{\epsi}$ is the projection onto $U_{\epsi}$, we have $P_{\epsi} x=x$. It follows that $T_{\bdel,\epsi}(x)= P_{\bdel} T(x)$. Since the image of $P_{\bdel}$ is $U_{\bdel}$, we have $T_{\bdel, \epsi}(x) \in U_{\bdel}$. Hence, $T_{\bdel, \epsi}|_{U_{\epsi}} \in \Hom_{k \mathfrak{G}}(U_{\epsi}, U_{\bdel})$. Next, let $\pmb{\eta}\in I^r$ with $\pmb{\eta}\neq \epsi$ and $x \in U_{\pmb{\eta}}$. By mutual orthogonality of the projections from Lemma \ref{P(epsilon) projection}, $P_{\epsi} x= P_{\epsi}P_{\eta} x=0$. Thus $T_{\bdel, \epsi}$ vanishes on every summand $U_{\pmb{\eta}}$ with $\pmb{ \eta} \neq \epsi$. 

    Finally, by Lemma \ref{P(epsilon) projection}, we have 
    \begin{align*}
        T&= \Id_{U^{\otimes r}} ~ T ~\Id_{U^{\otimes r}}\\
        &=\big( \sum_{\bdel \in I^r} P_{\bdel}\big) T \big( \sum_{\epsi \in I^r} P_{\epsi}\big)\\
        &= \sum_{\bdel, \epsi \in I^r} T_{\bdel, \epsi}.
    \end{align*}
    Hence $T$ decomposes its $(\bdel, \epsi)$-blocks.
\end{proof}

\subsection{Reduction to the orthogonal factors} By Proposition \ref{block decomposition of T}, the problem  reduces to the individual spaces $\Hom_{k \mathfrak{G}}(U_{\pmb{\epsilon}}, U_{\bdel})$. We now express these spaces in terms of the three orthogonal factors. 
\begin{lemma}\label{Hom G decomposition}
    Let $\epsi=(\epsilon_1, \ldots, \epsilon_r), \bdel=(\delta_1, \ldots, \delta_r) \in I^r$. For $\gamma \in I$, define 
    \[
    a_{\gamma}= \#\{ i: 1 \leq i \leq r, \epsilon_i= \gamma\}, \quad \text{ and } \quad b_{\gamma}= \#\{ i: 1 \leq i \leq r,\delta_i= \gamma\}
    \]
    Then $a_0+a_++a_-=r=b_0+b_++b_-.$ There are place-permutation maps $Q_{\epsi}$ and $Q_{\bdel}$ on $U^{\otimes r}$ whose restrictions give $\mathfrak{G}$-equivariant isomorphisms
    \[
    Q_{\epsi}:U_{\epsi} \xrightarrow{\sim} U_0^{\otimes a_0} \otimes U_+^{\otimes a_+} \otimes U_-^{\otimes a_-} \quad \text{ and } \quad 
    Q_{\bdel}:U_{\bdel} \xrightarrow{\sim} U_0^{\otimes b_0} \otimes U_+^{\otimes b_+} \otimes U_-^{\otimes b_-}.
    \]
    We use the same maps for the operators and their restrictions. Here $U_{\gamma}^{\otimes 0}=k$. Moreover, 
    \[
    \Hom_{k \mathfrak{G}}(U_{\epsi}, U_{\bdel}) \cong \bigotimes_{ \gamma \in I} \Hom_{k\Or(U_{\gamma})}(U_{\gamma}^{\otimes a_{\gamma}}, U_{\gamma}^{\otimes b_{\gamma}} )
    \]
    where $\Or(U_{\gamma})$ denotes $\Or(U_{\gamma}, \beta_U|_{U_{\gamma}})$. 
\end{lemma}
\begin{proof}
    Choose permutations $\pi_{\epsi}, \pi_{\bdel} \in \Sg_r$ such that 
    \[ 
    (\epsilon_{\pi_{\epsilon}(1)},\ldots, \epsilon_{\pi_{\epsilon}(r)}) =(\underbrace{0,\ldots,0}_{a_0}, \underbrace{+,\ldots,+}_{a_+}, \underbrace{-,\ldots,-}_{a_-}),\quad \text{ and } \quad
    (\delta_{\pi_{\delta}(1)},\ldots, \delta_{\pi_{\delta} (r)})= (\underbrace{0,\ldots,0}_{b_0},\underbrace{+,\ldots,+}_{b_+}, \underbrace{-,\ldots,-}_{b_-}).
    \] 
    Define the corresponding place-permutation on $U^{\otimes r}$ by
    \[
    Q_{\epsi}(x_1 \otimes \cdots \otimes x_r)=(x_{\pi_{\epsi}(1)} \otimes \cdots \otimes x_{\pi_{\epsi}(r)}) \quad \text{ and } \quad  Q_{\bdel}(x_1 \otimes \cdots \otimes x_r)=(x_{\pi_{\bdel}(1)} \otimes \cdots \otimes x_{\pi_{\bdel}(r)}), 
    \]
    where $x_1, \ldots, x_r \in U$. By the choice of $\pi_{\epsi}$, it follows that $Q_{\epsi}$ restricts to an isomorphism $Q_{\epsi}:U_{\epsi} \xrightarrow{\sim} U_0^{\otimes a_0} \otimes U_+^{\otimes a_+} \otimes U_-^{\otimes a_-},$ and similarly $Q_{\bdel}$ restricts to an isomorphism $Q_{\bdel}:U_{\bdel} \xrightarrow{\sim} U_0^{\otimes b_0} \otimes U_+^{\otimes b_+} \otimes U_-^{\otimes b_-}.$ They commutes with the diagonal action of $\mathfrak{G}$. For $g \in \mathfrak{G}$, 
    \begin{align*}
        Q_{\epsi} g^{\otimes r} (x_1 \otimes \cdots \otimes x_r) &=(gx_{\pi_{\epsilon}(1)} \otimes \cdots \otimes gx_{\pi_{\epsilon}(r)})\\
        &= g^{\otimes r} Q_{\epsi} (x_1 \otimes \cdots \otimes x_r).
    \end{align*}
    Similarly, one can show that $Q_{\bdel} g^{\otimes r}= g^{\otimes r} Q_{\bdel}$. Therefore, $Q_{\epsi}, Q_{\bdel} \in \End_{k \mathfrak{G}} (U^{\otimes r})$. Moreover, every place permutation is generated by adjacent transpositions. Since $\Psi_U(s_j)$, $1 \leq j \leq r-1$, give all adjacent place permutations, we also have $Q_{\epsi}, Q_{\epsi}^{-1}, Q_{\bdel}, Q_{\bdel}^{-1} \in \A$. The above two restricted isomorphisms induce an isomorphism 
    \begin{align*}        
    \Hom_{k \mathfrak{G}}(U_{\epsi}, U_{\bdel}) &\xrightarrow{\sim} \Hom_{k \mathfrak{G}} (U_0^{\otimes a_0} \otimes U_+^{\otimes a_+} \otimes U_-^{\otimes a_-}, ~U_0^{\otimes b_0} \otimes U_+^{\otimes b_+} \otimes U_-^{\otimes b_-}),\\
    T & \longmapsto Q_{\bdel } T Q_{\epsi}^{-1}. 
    \end{align*}
    Since $U_\gamma$, for $\gamma \in I$ are finite dimensional and by Proposition \ref{G is iso to direct product of}, we obtain the following isomorphism 
    \begin{align*}
        \Hom_{k \mathfrak{G}}(\bigotimes_{\gamma \in I} U_{\gamma}^{\otimes a_{\gamma}}, ~ \bigotimes U_{\gamma}^{\otimes b_{\gamma}})& \cong \Big ( \bigotimes_{\gamma \in I} \bigl [\bigl ( U_{\gamma}^{\otimes a_{\gamma}} \bigr)^{*} \otimes U_{\gamma}^{\otimes b_{\gamma}}\bigr ]
        \Big )^{\Pi_{\gamma \in I}\Or(U_{\gamma})}\\
        &\cong \bigotimes_{\gamma \in I} \bigl[ \bigl ( U_{\gamma}^{\otimes a_{\gamma}}\bigr)^{*} \otimes U_{\gamma}^{\otimes b_{\gamma}}\bigr]^{\Or(U_{\gamma})}\\
        & \cong \bigotimes_{\gamma \in I}  \Hom_{k \Or(U_{\gamma})}(U_{\gamma}^{\otimes a_{\gamma}}, U_{\gamma}^{\otimes b_{\gamma}}). 
    \end{align*}
    The second isomorphism holds because each orthogonal factor acts only on its corresponding tensor factor, so invariants can be taken separately. This proves the lemma. 
\end{proof}
For $\gamma \in I$, set $\beta_{\gamma}:= \beta_U|_{U_{\gamma}}$ and $\mathfrak{G}_{\gamma}:=\Or(U_{\gamma}, \beta_U|_{U_{\gamma}})$. The bilinear form $\beta_{\gamma}$ is nondegenerate and symmetric.
\begin{proposition} \label{Using Lehrer and Zhang paper}
Let $\gamma \in I = \{0, +, -\}$, and let $a_\gamma, b_\gamma \geq 0$. Then
\[
\Hom_{k \mathfrak{G}_{\gamma}}\left(U_\gamma^{\otimes a_\gamma}, U_\gamma^{\otimes b_\gamma}\right) \cong \left( \left( U_\gamma^{\otimes (a_\gamma + b_\gamma)} \right)^* \right)^{\mathfrak{G}_{\gamma}}.
\]
Moreover, if $a_\gamma + b_\gamma$ is odd, then $\Hom_{k \mathfrak{G}_{\gamma}}\left(U_\gamma^{\otimes a_\gamma}, U_\gamma^{\otimes b_\gamma}\right) = 0.$ If $a_\gamma + b_\gamma = 2m_{\gamma}$, then $
\Hom_{k \mathfrak{G}_{\gamma}}\left(U_\gamma^{\otimes a_\gamma}, U_\gamma^{\otimes b_\gamma}\right) $ is spanned by the pairing maps 
\[
T_{\gamma, D}:U_{\gamma}^{\otimes a_{\gamma}} \longrightarrow U_{\gamma}^{\otimes b_{\gamma}},
\]
where $D$ runs through all pairings of the $a_{\gamma}$ input positions and $b_{\gamma}$ output positions.
\end{proposition}
\begin{proof} 
If $a_{\gamma}=b_{\gamma}=0,$ both spaces are $k$, and the empty pairing corresponds to $\Id_k$. If $U_{\gamma}=0$ and $a_{\gamma}+b_{\gamma}>0$, both spaces are zero, and every pairing map is zero. We may therefore assume that $U_{\gamma} \neq 0$ and $a_{\gamma}+b_{\gamma}>0$. 

The nondegenerate bilinear form $\beta_{\gamma}$ induces a nondegenerate bilinear form $\beta_\gamma^{\otimes b_\gamma} : U_\gamma^{\otimes b_\gamma} \times U_\gamma^{\otimes b_\gamma} \longrightarrow k$ defined by
\[
\beta_{\gamma}^{\otimes b_\gamma}(y_1 \otimes \dots \otimes y_{b_\gamma},~ z_1 \otimes \dots \otimes z_{b_\gamma}) = \Pi_{j=1}^{b_\gamma} \beta_\gamma(y_j, z_j).
\]
For $b_{\gamma}=0$, we use the form $\beta_{\gamma}^{\otimes 0}(s,t)=st$ on $k$. For $T_\gamma \in \Hom\left(U_\gamma^{\otimes a_\gamma}, U_\gamma^{\otimes b_\gamma}\right)$, define a linear functional $\widehat{T}_\gamma : U_\gamma^{\otimes (a_\gamma + b_\gamma)} \longrightarrow k$ by
\[
\widehat{T}_\gamma(x_1 \otimes \dots \otimes x_{a_\gamma} \otimes y_1 \otimes \dots \otimes y_{b_\gamma}) = \beta_\gamma^{\otimes b_\gamma}\left(T_\gamma(x_1 \otimes \dots \otimes x_{a_\gamma}),~ y_1 \otimes \dots \otimes y_{b_\gamma}\right).
\]
Since $\beta_{\gamma}$ is nondegenerate, the correspondence $T_\gamma \longmapsto \widehat{T}_\gamma$ gives an isomorphism
\[
\Hom\left(U_\gamma^{\otimes a_\gamma}, U_\gamma^{\otimes b_\gamma}\right) \cong \left( U_\gamma^{\otimes (a_\gamma + b_\gamma)} \right)^*.
\]
We claim that $T_{\gamma}$ is $\mathfrak{G}_{\gamma}$-equivariant if and only if $\widehat{T}_{\gamma}$ is $\mathfrak{G}_{\gamma}$-equivariant. Suppose that $T_{\gamma}$ is $\mathfrak{G}_{\gamma}$-equivariant. For $g \in \mathfrak{G}_{\gamma}$, $x \in U_{\gamma}^{\otimes a_{\gamma}}$, and $y\in U_{\gamma}^{\otimes b_{\gamma}}$, we obtain
\begin{align*}
    \widehat{T}_{\gamma}(g^{\otimes a_{\gamma}}x \otimes g^{\otimes b_{\gamma}}y) &= \beta_{\gamma}^{\otimes b_{\gamma}}\big( T_{\gamma}(g^{\otimes a_{\gamma}}x), g^{\otimes b_{\gamma}} y\big)\\
    &=\beta_{\gamma}^{\otimes b_{\gamma}}\big( g^{\otimes b_{\gamma}}T_{\gamma}(x), g^{\otimes b_{\gamma}}y)\\
    &=\beta_{\gamma}^{\otimes b_{\gamma}}(T_{\gamma}(x), y)\\
    &= \widehat{T}_{\gamma}(x \otimes y).
\end{align*}
Thus $\widehat{T}_{\gamma} $ is $\mathfrak{G}_{\gamma}$-invariant. Conversely, suppose $\widehat{T}_{\gamma}$ is $\mathfrak{G}_{\gamma}$-invariant. Then $\beta_{\gamma}^{\otimes b_{\gamma}} \big( T_{\gamma}(g^{\otimes a_{\gamma}} x), ~ g^{\otimes b_{\gamma}}y \big)= \beta_{\gamma}^{\otimes b_{\gamma}} \big(T_{\gamma}(x),y \big). $ Since $g$ preserves $\beta_{\gamma}$, we have $\beta_{\gamma}^{\otimes b_{\gamma}} \big(T_{\gamma}(x),y \big)= \beta_{\gamma}^{\otimes b_{\gamma}} \big(g^{\otimes b_{\gamma}}T_{\gamma}(x), g^{\otimes b_{\gamma}}y \big)$. Therefore, 
\[
\beta^{\otimes b_{\gamma}}(T_{\gamma}(g^{\otimes a_{\gamma}}x)- g^{\otimes b_{\gamma}}T_{\gamma}(x), g^{\otimes b_{\gamma}} y)=0
\]
for every $y \in U_{\gamma}^{\otimes b_{\gamma}}$. Since $\beta_{\gamma}^{\otimes b_{\gamma}}$ is nondegenerate, and $g^{\otimes b_{\gamma}}$ is invertible, we obtain $T_{\gamma}(g^{\otimes a_{\gamma}} x)= g^{\otimes b_{\gamma}} T_{\gamma}(x)$. Hence $T_{\gamma}$ is $\mathfrak{G}_{\gamma}$-equivariant. We finally have 
\[
\Hom_{k\mathfrak{G}_{\gamma}}\!\left(U_\gamma^{\otimes a_\gamma}, U_\gamma^{\otimes b_\gamma}\right) \cong\left( \left( U_\gamma^{\otimes (a_\gamma + b_\gamma)} \right)\!^* \right)^{\mathfrak{G}_\gamma}.\]

We now apply the first fundamental theorem of invariant theory for the orthogonal group [\cite{LZ12}, Theorem 3.1]. The corresponding statement in positive characteristic follows from Proposition 3.6 and Section 9.1 from \cite{LZ12}. If $a_\gamma + b_\gamma$ is odd, then $\left( ( U_\gamma^{\otimes (a_\gamma + b_\gamma)}  )^* \right)^{\mathfrak{G}_\gamma} = 0. $ Therefore,
\[
\Hom_{k\mathfrak{G}_\gamma}\left(U_\gamma^{\otimes a_\gamma}, U_\gamma^{\otimes b_\gamma}\right) = 0.
\]
Now suppose that $a_\gamma + b_\gamma = 2m_\gamma$.
Let $D$ be a pairing of $\{1, \dots, a_\gamma, 1', \dots, b_\gamma'\}$. Identify the output label $j'$ with $a_{\gamma}+j$. Put $z_i = x_i,~ 1 \le i \le a_\gamma$, and $z_{a_\gamma + j} = y_j, ~1 \le j \le b_\gamma.$ For such a pairing $D$, define $f_D : U_\gamma^{\otimes 2m_\gamma} \longrightarrow k$ by
\[
f_D(z_1 \otimes \dots \otimes z_{2m_\gamma}) = \Pi_{\{p,q\} \in D} \beta_\gamma(z_p, z_q).
\]
By the first fundamental theorem for $\mathfrak{G}_\gamma$, $\left( \left( U_\gamma^{\otimes 2m_\gamma} \right)^* \right)^{\mathfrak{G}_\gamma} = \mathrm{span}_k \{f_D\},$ where $D$ runs over all pairings of the $2m_\gamma$ positions. 

We now describe the map corresponding to $f_D$. Set $d_{\gamma}:= \dim_k U_{\gamma}$. Choose a basis $\{u_1^{(\gamma)}, \dots, u_{d_\gamma}^{(\gamma)}\}$ of $U_\gamma$, and let $\{(u_1^{(\gamma)})^*, \dots, (u_{d_\gamma}^{(\gamma)})^*\}$ be its $\beta_\gamma$-dual basis, characterized by $\beta_{\gamma}(u_p^{(\gamma)}, (u_q^{(\gamma)})^*)=\delta_{p,q}$. Define
\[
\Omega_\gamma = \sum_{q=1}^{d_\gamma} u_q^{(\gamma)} \otimes (u_q^{(\gamma)})^* \in U_\gamma \otimes U_\gamma.
\]
For each pairing $D$, let $T_{\gamma, D}: U_{\gamma}^{\otimes a_{\gamma}}\longrightarrow U_{\gamma}^{\otimes b_{\gamma}}$ be the unique map satisfying 
\[
\beta_{\gamma}^{\otimes b_{\gamma}} (T_{\gamma,D}(x_1 \otimes \cdots \otimes x_{a_{\gamma}}), y_1 \otimes \cdots \otimes y_{b_{\gamma}})= f_D(x_1 \otimes \cdots \otimes x_{a_{\gamma}} \otimes y_1 \otimes \cdots \otimes y_{b_{\gamma}}).
\]
Equivalently, $T_{\gamma, D}$ is obtained from the edges of $D$ as follows:
\begin{itemize}
    \item An edge $\{i,j\} $ joining two input positions contributes the contraction
    \[
    x_i \otimes x_j \longmapsto \beta_\gamma(x_i, x_j).
    \]
    \item An edge $\{i, j'\} $ carries $x_i$ to the $j$-th output position.
    \item An edge $\{i', j'\}$ contributes the insertion $1 \longmapsto \Omega_\gamma$ in the $i$-th and $j$-th output positions.
\end{itemize}
From the last assertion, observe that $\beta_{\gamma}^{\otimes 2}(\Omega_{\gamma}, y_i \otimes y_j)= \beta_{\gamma}(y_i,y_j)$. Thus every edge of $D$ contributes exactly the corresponding factor in $f_D$, and hence $\widehat{T}_{\gamma, D}=f_D$. Hence $T_{\gamma, D}$ span $\Hom_{k \mathfrak{G}_{\gamma}}(U_{\gamma}^{\otimes a_{\gamma}}, U_{\gamma}^{\otimes b_{\gamma}})$. Finally
\[
\Hom_{k\mathfrak{G}_{\gamma}}\left(U_\gamma^{\otimes a_\gamma}, U_\gamma^{\otimes b_\gamma}\right) = \text{span}_k \{T_{\gamma,D}\},
\]
where $D$ runs through all pairings of the $a_\gamma + b_\gamma$ tensor positions. 
\end{proof}
For $a_{\gamma}=b_{\gamma}=0$, use the convention that the empty pairing corresponds to the identity map $k \longrightarrow k$.
\begin{lemma} \label{Brauer algebra action}
Let $\rho : \B_r(n^2)^{\mathrm{op}} \longrightarrow \End_k(U^{\otimes r})$
be the ordinary right Brauer algebra action associated with $\Or(U, \beta_U)$. Then
\[
\rho(\B_r(n^2)^{\mathrm{op}}) \subseteq \A.
\]
\end{lemma}
\begin{proof}
By Lemma~\ref{action for s_j} and Lemma~\ref{action for e_j}, for $1 \leq j \leq r-1$, we have
\[
\rho(R_j) = \Psi_U(s_{r-j}) \quad \text{and} \quad \rho(E_j) = \Psi_U(e_{r-j}).
\]
Thus, $\rho(R_j), \rho(E_j) \in \mathcal{A}$. Also, $\rho(1)= \Id_{U^{\otimes r}} \in \A$. Since the elements $R_j$ and $E_j$, for $1 \leq j \leq r-1$, generate $\B_r(n^2)$, it follows that $\rho(\B_r(n^2)^{\mathrm{op}}) \subseteq \A$.
\end{proof}
\begin{theorem} \label{Im of Brau of type C is central of G}
We have $ \Psi_W(\B(C_r,n)^{\mathrm{op}})= \End_{k\mathfrak{G}}(W)$.
\end{theorem}
\begin{proof}
    By Proposition \ref{Both the action commutes each other}, via $F$, $\A \subseteq \End_{k \mathfrak{G}}(U^{\otimes r})$. It remains to prove the reverse inclusion. Let $T \in \End_{k \mathfrak{ G}}(U^{\otimes r})$. For $\epsi, \bdel \in I^r$, put $T_{\bdel, \epsi}= P_{\bdel} T P_{\epsi}$. By Proposition \ref{block decomposition of T}, $T= \sum_{\bdel,\epsi \in I^r} T_{\bdel, \epsi}$ and $T_{\bdel, \epsi}|_{U_{\epsi}} \in \Hom_{k \mathfrak{G}} (U_{\epsi}, U_{\bdel})$. It is enough to show that $T_{\bdel, \epsi}\in \A$. 

    Under the isomorphism of Lemma \ref{Hom G decomposition}, the restriction $T_{\bdel, \epsi}|_{U_{\epsi}} \in \Hom_{k \mathfrak{G}}(U_{\epsi}, U_{\bdel})$ corresponds to $\Tilde{T}_{\bdel, \epsi}:= Q_{\bdel}\big(T_{\bdel, \epsi}|_{U_{\epsi}} \big)Q_{\epsi}^{-1} \in \bigotimes_{\gamma \in I} \Hom_{k \mathfrak{G}_{\gamma}}(U_{\gamma}^{\otimes a_{\gamma}}, ~U_{\gamma}^{\otimes b_{\gamma}})$. Now, there are two cases: 

    \textit{Case I:} Suppose that $a_{\gamma}+ b_{\gamma}= \text{ odd}$, for some $\gamma \in I$. Proposition \ref{Using Lehrer and Zhang paper} gives $\Hom_{k \mathfrak{G}_{\gamma}}(U_{\gamma}^{\otimes a_{\gamma}}, ~U_{\gamma}^{\otimes b_{\gamma}})=0$. Thus, $\Tilde{T}_{\bdel, \epsi} =0$, and hence $T_{\bdel, \epsi} \in \A$. 

    \textit{Case II:} Suppose  $a_{\gamma}+ b_{\gamma} \text{ is even}$, for every $\gamma \in I$. By Proposition \ref{Using Lehrer and Zhang paper}, each space $\Hom_{k \mathfrak{G}_{\gamma}}(U_{\gamma}^{\otimes a_{\gamma}},U_{\gamma}^{\otimes b_{\gamma}})$ is spanned by the pairing maps $T_{\gamma, D_{\gamma}}$, where $D_{\gamma}$ runs through all pairing of the $a_{\gamma}$ input positions and the $b_{\gamma}$ output positions. Therefore 
    \[
    \Tilde{T}_{\bdel, \epsi} =\sum\limits_{\pmb{D}} \lambda_{\pmb{D}} (T_{0,D_{0}} \otimes T_{+,D_{+}} \otimes T_{-,D_{-}}),
    \]
    where $\pmb{D}=(D_0, D_+, D_-)$ and $\lambda_{\pmb{D}} \in k$. Fix one such triple $\pmb{D}=(D_0, D_+, D_-)$. The input and output tensor positions have been arranged in the order $0, +, -$ by $Q_{\epsi}$ and $Q_{\bdel}$, respectively. Relabel the vertices of each $D_{\gamma}$ by their positions in these ordered tensor products. Their disjoint union $D:=D_0\cup D_+ \cup D_-$ is an ordinary Brauer diagram with $r$ input and $r$ output positions, since $\sum_{\gamma \in I} a_{\gamma}= \sum_{\gamma \in I} b_{\gamma}=r$. Each edge $D_{\gamma}$ joins positions corresponding to $U_{\gamma}$. By Lemma \ref{Brauer algebra action} $\rho(D) \in \A$. Define 
    \[
    S_{\pmb{D}}:= P_{\bdel} Q_{\bdel}^{-1} \rho(D) Q_{\epsi} P_{\epsi} \in \End_k(U^{\otimes r}).
    \]
    The projections belong to $\A$ by Lemma \ref{P(epsilon) projection}, and the place permutations and their inverses belong to $\A$ by the proof of Lemma \ref{Hom G decomposition}. Hence $S_{\pmb{D}} \in \A$. 
    
    To identify its restriction to $U_{\epsi}$, we use $\Omega_U= \Omega_0 + \Omega_++ \Omega_-$, $(p_{\gamma} \otimes p_{\gamma}) (\Omega_U)= \Omega_{\gamma}$. Here each $\Omega_{\gamma}$ is viewed in $U \otimes U$. These identities follow by computing the tensors in an orthonormal basis corresponding to $U= U_0 \perp U_+ \perp U_-$. For an input pair in $D_{\gamma}$, the ordinary Brauer action contracts using $\beta_U|_{U_{\gamma}}= \beta_{\gamma}$. An edge carries the input vector to its corresponding output position. For an output pair, the ordinary action inserts $\Omega_U$, and the output projections replace it with $\Omega_{\gamma}$. 
    
    By Proposition \ref{Using Lehrer and Zhang paper}, we have $S_{\pmb{D}}|_{U_{\epsi}}= Q_{\bdel}^{-1}(T_{0, D_0} \otimes T_{+, D_+} \otimes T_{-, D_-}) Q_{\epsi}$. Moreover, if $\pmb{\eta} \neq \epsi$, then Lemma \ref{P(epsilon) projection} gives $P_{\epsi}U_{\pmb{\eta}}=0$, and therefore $S_{\pmb{D}}(U_{\pmb{\eta}})=0$. Now define $S_{\bdel, \epsi}:= \sum \limits_{\pmb{D}} \lambda_{\pmb{D}} S_{\pmb{D}}$. Since every $S_{\pmb{D}} \in \A$, we have $S_{\bdel, \epsi} \in \A$. Furthermore, 
    \[
    S_{\bdel, \epsi}|_{U_{\epsi}}= Q_{\bdel}^{-1} \Tilde{T}_{\bdel, \epsi} Q_{\epsi}= T_{\bdel, \epsi}|_{U_{\epsi}}. 
    \]
    Both $S_{\bdel, \epsi}$ and $T_{\bdel, \epsi}$ vanish on $U_{\pmb{\eta}}$ whenever $\pmb{\eta} \neq \epsi$. By Lemma \ref{P(epsilon) projection}, $S_{\bdel, \epsi}=T_{\bdel, \epsi}$. Thus, $T_{\bdel, \epsi} \in \A$. 

    Therefore, in both cases $T_{\bdel, \epsi} \in  \A$ for $\epsi, \bdel \in I^r$. Using Proposition \ref{block decomposition of T}, we obtain 
    \[
    T= \sum\limits_{\bdel, \epsi \in I^r} T_{\bdel, \epsi} \in \A.
    \]
    Hence $\End_{k \mathfrak{G}} (U^{\otimes r}) \subset \A$, and therefore equality holds. 
    
    Finally, by Lemma \ref{2r fold tensor space V iso to r fold tensor space U}, for $d \in \B(C_r,n)$ and $g \in \mathfrak{G}$, 
    \[
    F \Psi_U(d) F^{-1}= \Psi_W(d) \quad \text{ and } \quad Fg^{\otimes r}F^{-1}= \Phi_W(g).
    \]
    Therefore, $F \A F^{-1}= \Psi_W(\B(C_r, n)^{\mathrm{op}})$ and $F \End_{k \mathfrak{G}}(U^{\otimes r})F^{-1}= \End_{k \mathfrak{G}}(W)$. Finally we prove $\Psi_W(\B(C_r, n)^{\mathrm{pp}}) = \End_{k \mathfrak{G}}(W)$. 
\end{proof}

\begin{theorem} \label{Im of G is central of type C}
Let $k$ be an algebraically closed field of characteristic $0$. We have $ \Phi_W(k\mathfrak{G})= \End_{\B(C_r,n)}(W)$.
\end{theorem}
\begin{proof}
    By Proposition \ref{G is iso to direct product of}, $\mathfrak{G} \cong \prod\limits_{\gamma \in I} \Or(U_{\gamma}, \beta_{\gamma})$ is reductive. Since $\ch~k =0$, the group $\mathfrak{G}$ is linearly reductive by [\cite{Mil18}, 5.18]. The representation $\Phi_W$ is rational, so $W$ is completely reducible as a $\mathfrak{G}$-module. Therefore, the finite-dimensional algebra $\Phi_W(k \mathfrak{G})$ acts faithfully and completely reducibly on $W$, and is consequently semisimple. Applying the double centralizer theorem [\cite{EtingofB11}, Theorem 5.18] to this algebra, we have 
    \[
    \End_{\End_{\Phi_W}(k \mathfrak{G})}(W)= \Phi_W(k \mathfrak{G}). 
    \]
    By Theorem \ref{Im of Brau of type C is central of G}, $\End_{\Phi_W(k \mathfrak{G})}(W)= \Psi_W(\B(C_r, n)^{\mathrm{op}})$. Hence, 
    \begin{align*}
        \End_{\B(C_r,n)}(W) &= \End_{\Psi(\B(C_r,n)^{\mathrm{op}})}(W)\\
        &= \End_{\End_{\Phi_W(k \mathfrak{G})}(W)}(W)\\
        &= \Phi_W(k \mathfrak{G}).
    \end{align*}
    Hence the proof follows. 
\end{proof}
Moreover, we proved the injectivity of $\Psi$. 
\begin{theorem} \label{injectivity for orthogonal case}
    The map $\Psi_U$ is injective if and only if $\frac{n(n-1)}{2} \geq r$. In particular, under this condition $\Psi_U$ induces a $k$-algebra isomorphism  $\B(C_r, n)^{\mathrm{ op}} \cong \End_{k \mathfrak{G}}(U^{\otimes r})$. 
\end{theorem}
\begin{proof}
    We prove in Theorem \ref{Im of G is central of type C} that $\Psi_U: \B(C_r, n)^{\mathrm{op}} \longrightarrow \End_{k \mathfrak{G}}(U^{\otimes r})$ is surjective. Therefore, it is enough to determine when $\dim_k \End_{k \mathfrak{G}}(U^{\otimes r})= \dim_k \B(C_r,n)^{\mathrm{op}}=\dim_k\B(C_r,n)$. 
    
    Write $d_{\gamma}= \dim_k U_{\gamma}$ for $\gamma \in I= \{0,+,-\}$. Recall from Proposition \ref{Orgonal decomposition of U} that $d_0=1,$ $d_+= \frac{n(n+1)}{2}-1$, $d_-= \frac{n(n-1)}{2}$. Suppose first that $\frac{n(n-1)}{2}\geq r$. Since $d_+-d_-=n-1 \geq 0$, we have $d_+ \geq d_- \geq r$. We first compute the dimension $\dim_k \End_{k \mathfrak{G}}(U^{\otimes r})$. For $\epsi, \bdel \in I^r$, let $a_{\gamma}$ and $b_{\gamma}$ be the numbers of occurrences of $\gamma$ in $\epsi$ and $\bdel$, respectively, as in Lemma \ref{Hom G decomposition}. By the block decomposition of equivariant endomorphisms and Lemma \ref{Hom G decomposition}, 
    \begin{align}  \label{eq: dim calculation for ortho case}
      \dim_k \End_{k\mathfrak{G}}(U^{\otimes r}) &= \sum_{\epsi, \bdel \in I^r} \prod_{\gamma \in I} \dim_k \Hom_{k \mathfrak{G}_{\gamma}} (U_{\gamma}^{\otimes a_{\gamma}}, U_{\gamma}^{\otimes b_{\gamma}}).       
    \end{align}
    It follows from Proposition \ref{Using Lehrer and Zhang paper} that 
    \[
    \dim_k \Hom_{k \mathfrak{G}_{\gamma}} (U_{\gamma}^{\otimes a_{\gamma}}, U_{\gamma}^{\otimes b_{\gamma}})=\dim_k\big[ (U_{\gamma}^{\otimes (a_{\gamma}+b_{\gamma})})^*\big]^{k \mathfrak{G}_{\gamma}}.
    \]
    If $a_{\gamma}+b_{\gamma}$ is odd for some $\gamma \in I$, the corresponding factor is zero. Thus only pairs for which $a_{\gamma}+b_{\gamma}$ is even contribute. For these pairs, write $m_{\gamma}= \frac{a_{\gamma}+b_{\gamma}}{2}$. Since $\sum_{a_{\gamma} \in I} a_{\gamma}= \sum_{\gamma \in I} b_{\gamma}=r$, we have $m_0+m_++m_-=r$. For $\gamma \in I$, if $r \leq d_{\gamma}$, then by [\cite{CLY}, Theorem 3.4], the pairing functional forms a basis for the corresponding invariant space. Hence 
    \[
    \dim_k \left ( (U_{\gamma}^{\otimes 2 m_{\gamma}})^{*}\right)^{\mathfrak{G_{\gamma}}} = (2m_{\gamma}-1)!!= \frac{(2m_{\gamma})!}{2^{m_{\gamma}}m_{\gamma}!}, \qquad \text{ for } \gamma \in I.
    \]
    Since $\mathfrak{G}_0=\Or(U_0) \cong C_2$ acts on the one-dimensional space $U_0$ by multiplication by $1$ or $-1$, it acts trivially on every even tensor power. Therefore, $\dim_k \left ( (U_0^{\otimes 2m_0})^* \right)^{\mathfrak{G}_0}=1$ for every $m_0 \geq 0$. 

    For a fixed triple of nonnegative integers $(m_0,m_+,m_-)$ satisfying $m_0+m_++m_-=r$, the concatenated sequence $(\epsilon_1, \ldots, \epsilon_r, \delta_1, \ldots, \delta_r)$ contains $2m_{0}$ zeros, $2m_+$ ``$+$" and $2m_-$ ``$-$". Thus, the number of such pairs is $\frac{(2r)!}{(2m_0)! (2m_+)! (2m_-)!}$. Finally, if $m_+ \leq r \leq d_-$ and $m_- \leq r \leq d_-$, then we obtain 
    \begin{align}
       \dim_k \End_{k \mathfrak{G}}(U^{\otimes r})&= \sum_{m_0+m_++m_-=r} \frac{(2r)!}{(2m_0)! (2m_+)! (2m_-)!}\frac{(2m_{+})!}{2^m_+ m_+!} \frac{(2m_{-})!}{2^m_+ m_-!} \\ \nonumber \noindent
       &= \sum_{m_0+m_++m_-=r} \frac{(2r)!}{(2m_0)! 2^{m_++m_-} m_+! m_-!}\\ \nonumber \noindent
       &= \sum_{j=m_++m_-,\newline j=0}^r \frac{(2r)!}{(2r-2j)! 2^{j} } \left ( \sum_{l=0}^j  \frac{1} {l!(j-l)!}\right ).
    \end{align}
    Since $\sum_{l=0}^j  \frac{1} {l!(j-l)!}= \frac{1}{j!} \sum_{l=0}^j \binom{j}{l}= \frac{2^j}{j!}$, we obtain
    \[
    \dim_k \End_{k \mathfrak{G}}(U^{\otimes r})= \sum_{ j=0}^r \frac{(2r)!}{(2r-2j)!j! }.
    \]
    Now we compute $\dim_k \B(C_r,n)$. By [\cite{CLY}, Theorem 1.1], the symmetric Brauer diagrams form a basis of $\B(C_r,n)$. We count these diagrams directly without using the formula $a_{2n}$ given in [\cite{CLY}, Theorem 1.1]. A symmetric Brauer diagram in $\B(C_r,n)$ has  $2r$ top vertices and $2r$ bottom vertices, paired by $2r$ edges. Its $4r$ vertices form $2r$ reflection pairs $\{x, \overline{x}\}$, where $\overline{x}$ is the reflection of $x$. In a symmetric diagram, each reflection pair is either joined internally or linked to exactly one other reflection pair. Consider two distinct reflection pairs $P=\{x,\overline{x}\}$ and $Q=\{y,\overline{y}\}$. If $x$ is joined to $y$, symmetry forces $\overline{x}$ to be joined to $\overline{y}$. Alternatively, if $x$ is joined to $\overline{y}$, symmetry forces $\overline{x}$ to be joined to $y$. These are the two possible ways to connect $P$ and $Q$ (in particular, $P$ and $Q$ are not self-symmetric). 
    
    Now, let $j$ be the number of groups of two reflection pairs linked together. These groups use $2j$ of the $2r$ reflection pairs. For a fixed $j$, we make the following choices:
    \begin{itemize}
        \item Choose the $2j$ reflection pairs that are connected to the other reflection pairs. There are $\binom{2r}{2j}$ possibilities. 
        \item Group these $2j$ reflection pairs $j$ groups of two. Basically, how many edges for Brauer diagrams. These are $(2j-1)(2j-3) \cdots 1=(2j-1)!!$.
        \item Each group has the two possibilities shown as above. The choices are independent giving $2^j$ possibilities.
    \end{itemize}
    Note that every reflection pair not selected must be joined internally, and this contributes no additional choice. Conversely, these choices determine a unique symmetric Brauer diagram. Hence, for a fixed $j$, the number of diagrams is $\binom{2r}{2j}(2j-1)!! 2^j$. Therefore, we obtain 
    \[
    \dim_k \B(C_r,n)= \sum_{j=0}^r \binom{2r}{2j}(2j-1)!! 2^j= \sum_{j=0}^r \frac{(2r)!}{(2r-2j)! j!}.
    \]
    Thus, $\dim_k\End_{k \mathfrak{G}}(U^{\otimes r})= \dim_k\B(C_r,n)= \dim_k \B(C_r,n)^{\mathrm{op}}$. This implies $\Psi_U$ is injective, and hence an $k$-algebra isomorphism.   

    Conversely, suppose that $\frac{n(n-1)}{2}<r$, i.e., $d_- < r$. For $\gamma \in \{+,-\}$, let $\rho_{\gamma}: \B_{m_{\gamma}}(d_{\gamma})^{\mathrm{op}} \longrightarrow \End_{k \mathfrak{G}_{\gamma}}(U_{\gamma}^{\otimes m_{\gamma}})$ be the $k$-algebra homomorphism. By [\cite{DH09}, Lemma 7.1] together with Proposition \ref{Using Lehrer and Zhang paper}, we have
    \begin{align} \label{eq: injectivity converse eq}
        \dim_k \big(U_{\gamma}^{\otimes 2m_{\gamma})^* \big)^{\mathfrak{G}_{\gamma}}} &= \dim_k \End_{k \mathfrak{G}_{\gamma}}(U_{\gamma}^{\otimes m_{\gamma}})\\ \nonumber \noindent
        & =\dim_k \B_{m_{\gamma}}(d_{\gamma})- \dim_k \ker \rho_{\gamma}\\ \nonumber \noindent
        &=\frac{(2m_{\gamma})!}{2^{m_{\gamma}}m_{\gamma}!}- \sum_{\lambda\in (2\mathcal{P}_{m_{\gamma}})',\lambda_1 >d_{\gamma}} \dim_k S^{\lambda}\\\nonumber \noindent
        &\leq \frac{(2m_{\gamma})!}{2^{m_{\gamma}}m_{\gamma}!},
    \end{align}
    where $(2\mathcal{P}_{m_{\gamma}})'$ denotes the set of conjugates of partition of $2m_{\gamma}$ with even parts. Now consider $(m_0, m_+, m_-)=(0,0,r)$. Since $(r,r) \in (2\mathcal{P}_{m_{\gamma}})'$ and $r > d_-$, it follows from (\ref{eq: injectivity converse eq}) that 
    \[
    \dim_k \big( (U_-^{\otimes 2r})^* \big)^{\mathfrak{G}} \leq \frac{(2r)!}{2^r r!}- \dim_k S^{(r,r)} < \frac{(2r)!}{2^r r!}.
    \]
    Since $\dim_l \big ( U_0^{\otimes 2m_0})^*\big)^{\mathfrak{G}_0}=1$ for every $m_0 \geq 0$, separating the summand corresponding to the triple $(0,0,r)$ from (\ref{eq: dim calculation for ortho case}), we obtain 
    \begin{align*}
        \dim_k \End_{k \mathfrak{G}}(U^{\otimes r}) & \leq \dim_k \big( (U_-^{\otimes 2r})^* \big)^{\mathfrak{G}_-} + \sum_{\substack{m_0+m_++m_-=r\\ (m_0,m_+,m_-)\neq(0,0,r)}}\frac{(2r)!}{(2m_0)!2^{m_++m_-}m_+!m_-!}\\
       &< \frac{(2r)!}{2^r r!}+\sum_{\substack{m_0+m_++m_-=r\\ (m_0,m_+,m_-)\neq(0,0,r)}}\frac{(2r)!}{(2m_0)!2^{m_++m_-}m_+!m_-!}\\
       &= \sum_{m_0+m_++m_-=r}\frac{(2r)!}{(2m_0)!2^{m_++m_-}m_+!m_-!}\\
       &= \sum_{j=0}^r\frac{(2r)!}{(2r-2j)!j!}\\
       &= \dim_k \B(C_r, n).
    \end{align*}
    Therefore, $\dim_k \End_{k \mathfrak{G}}(U^{\otimes r})<\dim_k \B(C_r, n) $, which contradicts the fact that $\Psi_U$ is not injective. Hence the proof follows.    
\end{proof}
\section{The symplectic case} \label{SEC: The symplectic case} 
Throughout this section, let $V$ be a $2n$-dimensional vector space over an algebraically closed field $k$ of characteristic zero unless otherwise specified, equipped with a nondegenerate alternating bilinear form $\beta$. Recall the symplectic basis and $\Pi_V$ from Section \ref{Sympletic Schur-Weyl duality}. Set $U=V \otimes V$ and define $\beta_U(v \otimes w, v' \otimes w')= \beta(v, v')\beta(w,w')$. Since $\beta$ is alternating and nondegenerate, $\beta_U$ is symmetric and nondegenerate.

Let $u_{ab}=v_a \otimes v_b$, for $1 \leq a, b \leq 2n$, and let $\{u^{a,b}\}$ be the $\beta_U$-dual basis such that $\beta_U(u_{a,b}, u^{c,d})= \delta_{a,c} \delta_{b,d}$. Define 
\[
\Omega_U= \sum_{a,b=1}^{2n} u_{a,b} \otimes u^{a,b} \in U \otimes U, \quad \tau(v \otimes w)= w \otimes v \in \End_k(U), \quad c(v \otimes w)=\beta(v,w) \Pi_V \in \End_k(U). 
\]
Let $W=V^{\otimes 2r}$, and use $k$-linear isomorphism $F: U^{\otimes r} \longrightarrow W$ from Lemma \ref{2r fold tensor space V iso to r fold tensor space U}. Specializing $\delta =-2n$ from (\ref{embedding from CLY}), we obtain an injective $k$-algebra homomorphism
\[
\phi: \B(C_r,-2n) \hookrightarrow \B_{2r}(-2n),
\]
whose images are determined by (\ref{phi send the generator of type C to Brauer}). The map $\phi$ sends the generators of $\B(C_r,-2n)$ as in (\ref{phi send the generator of type C to Brauer}). Let $\tilde{\rho}$ denote the sympletic Brauer action on $W$ from Section \ref{Sympletic Schur-Weyl duality}. The induced $k$-algebra homomorphisms are 
\begin{align*}
    \Psi_W^{\mathrm{sp}} \B(C_r, -2n)^{\mathrm{op}} &\longrightarrow \End_k(W), \qquad \Psi_W^{\mathrm{sp}}(d)= \tilde{\rho}(\phi(d)),\\
    \Psi_U^{\mathrm{sp}}: \B(C_r,-2n)^{\mathrm{op}} &\longrightarrow \End_k(U^{\otimes r}), \qquad \Psi_U^{\mathrm{sp}}(d)= F^{-1} \Psi_W^{\mathrm{sp}} (d) F. 
\end{align*}
We now describe the action of the generators of $\B(C_r, -2n)$ on $U^{\otimes r}$ and compare it with the actions given in Section \ref{the right action of type C}.

\begin{lemma}\label{action for symplectic case}
    For $1 \leq j \leq r-1$, the actions of $s_j$ and $e_j$ on $U^{\otimes r}$ are as same as in Lemma \ref{action for s_j} and Lemma \ref{action for e_j}, using the present $\beta_U$ and $\Omega_U$. Moreover, 
    \[
    \Psi_U^{\mathrm{sp}}(s_0)= -\Id_U^{\otimes(r-1)} \otimes \tau \quad \text{ and } \quad \Psi_U^{\mathrm{sp}}(e_0)= \Id_U^{\otimes(r-1)} \otimes c. 
    \]
    \end{lemma}
    \begin{proof}
        For $s_j$, the proof follows similarly to Lemma \ref{action for s_j}. Indeed, each $R_j$ acts by the negative of the flip, so the two negative signs in $\phi(s_j)= R_{r-j} R_{r+j}$ cancel. 

        We identify the action of $e_j$ explicitly. Let $F_2$ denote the isomorphism of Lemma \ref{2r fold tensor space V iso to r fold tensor space U} for $r=2$, so that $F_2\left( (v \otimes w) \otimes (v' \otimes w')\right)= v \otimes v' \otimes w' \otimes w$. We obtain 
        \[
        F_2^{-1}(\Pi_V \otimes \Pi_v)= \sum_{a,b=1}^{2n}(v^a \otimes v_b) \otimes (v_a \otimes v^b)= - \sum_{a,b=1}^{2n} (v_a \otimes v_b) \otimes (v^{a} \otimes v^b)= -\Omega_U.
        \]
        Now put $i=r-j$. Under $F$, two factors $v \otimes w$ and $v' \otimes w'$ in positions $i$ and $i+1$ occupy the four $V$-positions $i, i+1, \overline{i+1}, \overline{i},$ in the order $v,v',w',w$. The map $\phi(e_j)=E_{r-j}E_{r+j}$ contracts the first two and the last two of these positions and inserts $\Pi_V$ into each pair. Pulling back this action gives 
        \begin{align*}
            \beta(v,v') \beta(w',w) F_2^{-1}(\Pi_V \otimes \Pi_V)&=\left(-\beta(v,v') \beta(w,w') \right)(-\Omega_U)\\
            =\beta_U*v \otimes w, v'\otimes w') \Omega_U.
        \end{align*}
        All the other tensor factors remain unchanged. By linearity this is as same as in Lemma \ref{action for e_j}. 

        Similarly, by Lemma \ref{action for s_0} and Lemma \ref{action for e_0}, apply to $s_0$ and $e_0$. On the two central $V$-positions $R_r$ acts by negative flip and $E_r$ acts by $c$. These become $-\tau$ and $c$, on the last $U$-factor. 
    \end{proof}

The actions of $s_0$ and $e_0$ lead us to study the joint eigenspaces of $\tau$ and $c$.
\begin{lemma}
    The maps $\tau$ and $c$ satisfy 
    \[
    \tau^2= \mathrm{Id}_U, \quad c^2=-2nc, \quad \tau c =c \tau=-c. 
    \]
    Both maps are self-adjoint with respect to $\beta_U$. Moreover, $\beta_U( \Pi_V, \Pi_V)=2n$. 
\end{lemma}
\begin{proof}
    The definition of $\Pi_V$ gives $\tau(\Pi_V)=-\Pi_V$, and $c(\Pi_V)=-2n \Pi_V$. Together with the alternating property of $\beta$, these identities imply the stated relations as in Lemma \ref{tau and c are selfadjoint w rt betaU}. 

    Self-adjointness of $\tau$ follows from the same calculation as in the same lemma. For $v, w \in V$, we have $\beta_U(\Pi_V, v \otimes w)=-\beta(v,w)$. Hence, $c(z)= -\beta_U(z, \Pi_V) \Pi_V$ for $z \in U$, which proves that $c$ is self adjoint. Applying this identity to $\Pi_V$ and using $c(\Pi_V)=-2n \Pi_V$ we obtain $\beta_U(\Pi_V, \Pi_V)=2n$.
\end{proof}
Define $U_0:= k \Pi_V$, $U_+=: \Sym^2(V)$, and $U_-:= \Lambda_0^2(V):= \Lambda^2(V) \cap \ker c$. 
\begin{proposition} \label{sym case G is iso to product}
    Let $\ch~k \neq 2n$. Then we have the orthogonal decomposition $U=U_0 \perp U_+ \perp U_-$. The corresponding orthogonal projections are 
    \[
    p_0= - \frac{1}{2n}c, \quad p_+= \frac{\Id_U+\tau}{2}, \quad p_-= \frac{\Id_U-\tau}{2} + \frac{1}{2n}c.
    \]
\end{proposition}
\begin{proof}
    Since $c \tau= -c$,and $c$ vanishes on $\Sym^2(V)$. Moreover, $\Pi_V \in \Lambda^2(V)$ and $c(\Pi_V)= -2n \Pi_V \neq 0$. Similar to the Proposition \ref{decomp of Sym2(V)}, with $\Lambda^2(V)$ in place of $\Sym^2(V)$, we obtain 
    \[
    \Lambda^2(V)= k \Pi_V \oplus \Lambda_0^2(V). 
    \]
    Orthogonality follows as in Proposition \ref{Orgonal decomposition of U} from the self-adjointness of $\tau$ and $c$. For $\gamma, \eta \in I$, we have 
    \[
    p_{\gamma}|_{U_{\gamma}}=\begin{cases}
        \Id_{U_{\eta}}, & \gamma =\eta\\
        0, & \gamma= \eta.
    \end{cases}
    \]
    Hence, $p_{\gamma}^2= p_{\gamma}$, $\mathrm{Im}(p_{\gamma})= U_{\gamma}$, and $\ker p_{\gamma} = \oplus_{\eta \neq \gamma} U_{\eta}= U_{\gamma}^{\perp}$. 
    Thus $p_{\gamma}$ is orthogonal projection onto $U_{\gamma}$. 
\end{proof}
Define the group $\mathfrak{G}_{\mathrm{sp}}:= \{ g\in \Or(U, \beta_U)L g \tau = \tau g , g c=cg\}$. Write $\beta_{\gamma}= \beta_U|U_{\gamma}$ for $\gamma \in I$. 
\begin{proposition}\label{symplectic case G is iso to product of orthogonal group}
    Restriction to the three summands induces an isomorphism \[
    \mathfrak{G}_{\mathrm{sp}} \cong \Or(U_0, \beta_U|_{U_0}) \times \Or(U_+, \beta_U|_{U_+}) \times \Or(U_-, \beta_U|_{U_-}).
    \]
    In particular, $\mathfrak{G}_{\mathrm{sp}} \cong C_2 \times \Or_{n(2n+1)}(k) \times \Or_{n(2n-1)-1}(k)$.
\end{proposition}
\begin{proof}
    The eigenvalues of $(\tau, c)$ on $U_0, U_+, U_-$ are, respectively, $(-1, -2n), (1,0)$ and $(-1,0)$. These pairs are distinct. Hence every element commuting with $\tau$ and $c$ preserves each summand. Conversely, for $g_{\gamma} \in \Or(U_{\gamma}, \beta_{\gamma})$, $\gamma \in O$, write $g=g_0 \oplus g_+ \oplus g_-$. Then $g \in \Or(U,\beta_U)$, $g \tau =\tau g$ and $gc=cg$, and hence $g \in \mathfrak{G}_{\mathrm{sp}}$. 

    The three summands have dimensions 
    \[
    \dim_k U_0=1, \quad \dim_k U_+= n(2n+1) \quad \dim_k U_-=n(2n-1)-1.
    \]
    The proof follows as in Lemma \ref{O(omegav) cong C2} and Corollary \ref{G is isomorphic to C2 times O times O}. Here $\Or_0(k)$ is understood to be the trivial group. 
\end{proof}
Define the diagonal action of $\mathfrak{G}_{\mathrm{sp}}$ on $U^{\otimes r}$ and $W$ via $F$ by 
\[
\Phi_U^{\mathrm{sp}}(g)= g^{\otimes r}, \quad \Phi_W^{\mathrm{sp}}(g)= F g^{\otimes r} F^{-1}.
\]
Extend these representations linearly to $k \mathfrak{G}_{\mathrm{sp}}$.
\begin{lemma}\label{both action commute for symplectic case}
    The left action of $\mathfrak{G}_{\mathrm{sp}}$ on $W$ commutes with the right action of $\B(C_r,-2n)$. Thus, 
    \[
    \Phi_W^{\mathrm{sp}}(g) \Psi_W^{\mathrm{sp}}(d)= \Psi_W^{\mathrm{sp}}(d) \Phi_W^{\mathrm{sp}}(g)
    \]
    for all $g \in \mathfrak{G}_{\mathrm{sp}}$ and $d \in \B(C_r, -2n)$. 
\end{lemma}
\begin{proof}
    Via $F$, it suffices to verify that $g^{\otimes r}$ commutes with the generator actions on $U^{\otimes r}$. Since $g \in \Or(U,\beta_U)$, $\beta_U(gx,gy)= \beta_U(x,y)$, and $(g \otimes g)(\Omega_U)= \Omega_U$. Therefore the proof of Proposition \ref{Both the action commutes each other} applies to $s_j$ and $e_j$ for $1 \leq j \leq r-1$. 

    The remaining generators $s_0$ and $e_0$ act on the last tensor factor by $-\tau$ and $c$, respectively. These commute with $g$ because $g(-\tau)= (-\tau) g$, $gc=cg$. Hence $g^{\otimes r}$ commutes with every generator action. Conjugating by $F$ proves the lemma. 
\end{proof}
We now prove the symplectic part of Theorem \ref{Im of Brau of type C is central of G} and Theorem \ref{Im of G is central of type C} by showing that the preceding commuting actions satisfy the double centralizer property. 
\begin{theorem} \label{sym case bicentralizer theorem}
    The images are mutual centralizers in $\End_k(W)$:
    \begin{align*}
        Psi^{\mathrm{sp}} (\B(C_r, -2n)^{\mathrm{op}}& = \End_{k \mathfrak{G}_{\mathrm{sp}}}(W), \text{ provided $\ch~k \neq 2n$;}\\
        \Phi_W^{\mathrm{sp}}(k \mathfrak{G}_{\mathrm{sp}}) &= \End_{\B(C_r, -2n)}(W), \text{ provided $\ch~k =0$}.
    \end{align*}
    \[
    \Psi^{\mathrm{sp}} (\B(C_r, -2n)^{\mathrm{op}} = \End_{k \mathfrak{G}_{\mathrm{sp}}}(W) \qquad \text{ and } \qquad  
    \]
\end{theorem}
\begin{proof}
        Denote $\A_{\mathrm{sp}}=\Psi_U^{\mathrm{sp}}(\B(C_r, -2n)^{\mathrm{op}}) \subseteq \End_k(U^{\otimes r})$.
        By Lemma \ref{both action commute for symplectic case}, we have $\A_{\mathrm{sp}} \subseteq \End_{k \mathfrak{G}_{\mathrm{sp}}}(U^{\otimes r})$. We prove the reverse inclusion. By Lemma \ref{action for symplectic case} and Proposition \ref{symplectic case G is iso to product of orthogonal group}, the projections on the last tensor satisfy
        \[
        p_0^{(r)} = - \frac{1}{2n} \Psi_U^{\mathrm{sp}}(e_0), \quad p_+^{(r)}=\frac{1}{2}(\Id_{U^{\otimes r}}- \Psi_U^{\mathrm{sp}}(s_0), \quad p_-^{(r)}= \Id_{U^{\otimes r}}-p_0^{(r)}-p_+^{(r)}. 
        \]
        Thus $p_{\gamma}^{(r)} \in \A_{\mathrm{sp}}$ for every $\gamma \in I$. Conjugating by place permutations and taking products, as in Lemma \ref{projection arbitrary position} and Lemma \ref{P(epsilon) projection}, gives $p_{\gamma}^{(i)}, P_{\epsi} \in \A_{\mathrm{sp}}$ for $\gamma \in I$, $1 \leq i \leq r$, $\epsi \in I^r$. The permutation $Q_{\epsi}$ and their inverse also belong to $\A_{\mathrm{sp}}$, as in the proof of Lemma \ref{Hom G decomposition}.

        Since $\dim_k U=4n^2$, let $\rho: \B_r(4n^2)^{\mathrm{op}} \longrightarrow \End_k(U^{\otimes r})$ denote the ordinary right Brauer action associated with $(U,\beta_U)$. By Lemma \ref{action for symplectic case}, 
        \[
        \rho(R_i)= \Psi_U^{\mathrm{sp}}(s_{r-i}), \qquad \rho(E_i)= \Psi_U^{\mathrm{sp}}(e_{r-i}) \text{ for } 1 \leq i \leq r-1.
        \]
        Therefore, the proof of Lemma \ref{Brauer algebra action} gives $\rho(\B_r(4n^2))^{\mathrm{op}} \subset \A_{\mathrm{sp}}$. By Proposition \ref{sym case G is iso to product} and Proposition \ref{symplectic case G is iso to product of orthogonal group}, the forms $\beta_{\gamma}$ are nondegenerate and symmetric, and $\mathfrak{G}_{\mathrm{sp}} \cong \prod_{\gamma \in I} \Or(U_{\gamma}, \beta_{\gamma})$. Hence the $\Hom$-space decomposition of Lemma \ref{Hom G decomposition} and the spanning result of Proposition \ref{Using Lehrer and Zhang paper} apply to these summands. 

        Let $T \in \End_{k \mathfrak{G}_{\mathrm{sp}}}(U^{\otimes r})$. As in Proposition \ref{block decomposition of T} $T=\sum_{\bdel, \epsi \in I^r}P_{\bdel}T{\epsi}$. Following the proof of Theorem \ref{Im of Brau of type C is central of G}, each block is a linear combination of $P_{\bdel}Q_{\bdel}^{-1} TQ_{\epsi}P_{\epsi}$, where the linear combination is over all $D$, which is the union of the three pairing diagrams. Hence $\A_{\mathrm{sp}} = \End_{k \mathfrak{G}_{\mathrm{sp}}}(U^{\otimes r})$. Conjugating by $F$ proves $\A_{\mathrm{sp}}= \End_{k\mathfrak{G}_{\mathrm{sp}}}(W)$. 

        Finally, $\mathfrak{G}_{\mathrm{sp}}$ is a product of orthogonal groups, so its representation on $W$ is completely reducible in characteristic zero. By the double centralizer theorem, we obtain $\Phi_W^{\mathrm{sp}}(k \mathfrak{G}_{\mathrm{sp}})= \End_{\B(C_r, -2n)}(W)$.
        \end{proof}
        
\begin{theorem} \label{sym case when the map is faithful}
    $\B(C_r,-2n) \cong \End_{k \mathfrak{G}}(U^{\otimes r})$ if and only if $n(2n-1)-1\geq r$. Under this condition, $\Psi_U^{\mathrm{sp}}$ is an $k$-algebra isomorphism.
\end{theorem}
\begin{proof}
Surjectivity follows from Theorem \ref{sym case bicentralizer theorem} via $F$. By Proposition \ref{symplectic case G is iso to product of orthogonal group}, the dimensions of the three summands are 
\[
d_0=1, \qquad d_+=n(2n+1), \qquad d_-=n(2n-1)-1.
\]
Suppose $r \leq d_-$. Then $d_+ \geq d_- \geq r$. By a similar argument as in Theorem \ref{injectivity for orthogonal case}, we have 
\[
\dim_k \End_{k \mathfrak{G}_{\mathrm{sp}}}(U^{\otimes r})= \sum_{j=0}^r \frac{(2r)!}{(2r-2j)!j!}= \dim_k \B(C_r,-2n).
\]
The second equality follows because $\dim_k\B(C_r,-2n)= \dim_k \B(C_r,n)$, as the dimension of $\B(C_r,\delta)$ is independent of the loop parameter $\delta$. Thus $\Psi_U^{\mathrm{sp}}$ is injective if and only if $n(2n-1)-1\geq r$. 
\end{proof}

 \bibliographystyle{abbrv}
 \bibliography{Bibliography.bib}
\end{document}